\documentclass[11pt]{article}

\usepackage[T1]{fontenc}
\usepackage[utf8]{inputenc}
\usepackage{fullpage}
\usepackage{lmodern}

\usepackage{amsmath,amsfonts,amssymb,amsthm}
\usepackage{cite}
\usepackage{algorithm}
\usepackage[noend]{algpseudocode}
\usepackage{authblk}
\usepackage[colorlinks=true,linkcolor=blue,citecolor=blue,urlcolor=blue]{hyperref}

\usepackage{graphicx}
\usepackage{tikz}
\usetikzlibrary{patterns}
\definecolor{colA}{RGB}{31,90,166}
\definecolor{colC}{RGB}{204,85,0}
\definecolor{colD}{gray}{0.42}
\tikzset{
  elA/.style={circle,draw=colA,fill=colA,line width=0.6pt,inner sep=0pt,minimum size=4.4pt},
  elC/.style={circle,draw=colC,fill=white,line width=0.9pt,inner sep=0pt,minimum size=4.4pt},
  elD/.style={circle,draw=none,inner sep=0pt,minimum size=4.4pt,path picture={
    \draw[colD,line width=0.9pt] (path picture bounding box.south west)--(path picture bounding box.north east)
      (path picture bounding box.north west)--(path picture bounding box.south east);}},
  zeA/.style={rectangle,draw=colA,fill=colA,line width=0.6pt,inner sep=0pt,minimum size=4.4pt},
  zeC/.style={rectangle,draw=colC,fill=white,line width=0.9pt,inner sep=0pt,minimum size=4.4pt},
  zeD/.style={rectangle,draw=colD,fill=white,line width=0.6pt,inner sep=0pt,minimum size=4.8pt,path picture={
    \draw[colD,line width=0.7pt] (path picture bounding box.south west)--(path picture bounding box.north east)
      (path picture bounding box.north west)--(path picture bounding box.south east);}},
  piv/.style={circle,draw=black,line width=0.5pt,inner sep=0pt,minimum size=9pt},
  zoneA/.style={fill=colA!13},
  zoneD/.style={fill=black!8},
  toA/.style={pattern=north east lines,pattern color=colA!60},
  toD/.style={pattern=north west lines,pattern color=black!32},
}

\DeclareMathOperator*{\argmin}{arg\,min}
\DeclareMathOperator{\sign}{sign}

\newcommand{\R}{\mathbb{R}}
\newcommand{\cO}{\mathcal{O}}
\newcommand{\B}{\mathcal{B}}
\newcommand{\J}{\mathcal{J}}
\newcommand{\U}{\mathcal{U}}
\newcommand{\lo}{\lambda_{\mathrm{lo}}}
\newcommand{\hi}{\lambda_{\mathrm{hi}}}
\newcommand{\ls}{\lambda^\star}
\newcommand{\lh}{\hat{\lambda}}
\newcommand{\nh}{\hat{\nu}}
\newcommand{\norm}[1]{\|#1\|_{1,\infty}}
\newcommand{\dnorm}[1]{\|#1\|_{\infty,1}}

\newtheorem{theorem}{Theorem}
\newtheorem{proposition}{Proposition}
\newtheorem{lemma}{Lemma}
\newtheorem{corollary}{Corollary}
\theoremstyle{remark}
\newtheorem{remark}{Remark}

\title{\textbf{Linear-Time Projection onto the $\ell_{1,\infty}$ Norm Ball}}
\date{December 24, 2026}
\author{Laurent Condat\thanks{Contact: see https://lcondat.github.io/}\\
King Abdullah University of Science and Technology (KAUST), Thuwal, Saudi Arabia}

\begin{document}
\maketitle

\begin{abstract}
We consider the Euclidean projection of a matrix of size $n\times m$ onto the $\ell_{1,\infty}$ norm ball,
that is, onto the set of matrices for which the sum, over the rows, of the largest absolute value in each row is at most a prescribed radius.
This operation is a basic building block for structured sparsity in machine learning and signal processing.
For exact algorithms, that is, algorithms that return the projection after a finite number of steps, the best worst-case complexity bound known so far is $\cO\big(nm\log(nm)\big)$.
We propose an exact algorithm whose worst-case complexity is $\cO(nm)$, which is optimal. The algorithm is a two-level breakpoint search: at every round, a weighted median of row-wise pivots is tested,
which allows us to discard a constant fraction of the elements still under consideration,
while the rows that are completely resolved are aggregated into a single affine function. 
\end{abstract}

\section{Introduction}\label{sec:intro}

Let $n\geq 1$ and $m\geq 1$ be integers. We denote by $\R^{n\times m}$ the set of real matrices with $n$ rows and $m$ columns.
We use uppercase letters for matrices and lowercase letters for their elements; for instance, the elements of $X\in\R^{n\times m}$ are denoted by $x_{i,j}\in\R$, for $i=1,\ldots,n$ and $j=1,\ldots,m$.
The $\ell_{1,\infty}$ norm of $X\in\R^{n\times m}$ is
\begin{equation}
\norm{X} := \sum_{i=1}^n \max_{j=1,\ldots,m} |x_{i,j}|;
\end{equation}
that is, the $\ell_1$ norm of the vector formed by the $\ell_\infty$ norms of the rows of $X$. Given a radius $s>0$, the $\ell_{1,\infty}$ norm ball is
\begin{equation}
\B_s := \big\{X\in\R^{n\times m}\ :\ \norm{X}\leq s\big\}.
\end{equation}
Given $Y\in\R^{n\times m}$, we consider the computation of the projection of $Y$ onto $\B_s$:
\begin{equation}
P_{\B_s}(Y) := \argmin_{X\in\B_s}\ \frac{1}{2}\|X-Y\|_{\mathrm{F}}^2,\label{eq:pb}
\end{equation}
where $\|\cdot\|_{\mathrm{F}}$ denotes the Frobenius norm. Since $\B_s$ is a nonempty closed convex set, the projection exists and is unique.

The $\ell_{1,\infty}$ norm promotes structured sparsity: constraining or penalizing it tends to set entire rows to zero, while the elements of the remaining rows are clipped at a row-dependent level \cite{tur05,qua09}.
It has been used for simultaneous variable selection, multi-task learning, and
the sparsification of neural networks \cite{tur05,qua09,per24}.
Another example is the convex relaxation of $K$-means clustering and image segmentation proposed in \cite{con17}, in which a constraint of the form $\norm{Z}\leq K$
on an assignment matrix $Z$ is a convex relaxation of the constraint that at most $K$ clusters are used;
the projection onto the $\ell_{1,\infty}$ ball was considered too costly there, and a splitting technique was designed to avoid it.
Projected gradient methods and proximal splitting algorithms
that handle such a constraint directly call the projection \eqref{eq:pb} at every iteration,
so that its computational cost is critical.

For vectors, the projection onto the $\ell_1$ ball can be computed exactly in linear time  \cite{bru84,mac89,kiw08,con16}. For matrices and the $\ell_{1,\infty}$ ball, no exact algorithm with complexity linear in the number $nm$ of elements was known, to the best of our knowledge:
the algorithm of Quattoni et al.~\cite{qua09} has complexity
$\cO\big(nm\log(nm)\big)$, and this worst-case bound has not been improved since; see Section~\ref{sec:related}.

\paragraph{Contribution.} We propose an algorithm that computes $P_{\B_s}(Y)$ exactly, in a finite number of steps and with worst-case complexity $\cO(nm)$ (Theorem~\ref{th:main}). Since every element of $Y$ has to be read, this is optimal. The algorithm proceeds in at most $\lfloor \log_{4/3}(nm)\rfloor+1$ rounds;
at every round, the work is proportional to the number of candidates, which are the matrix elements whose status is still undetermined and at most one virtual zero element per row, and this number decreases by at least one fourth.
Numerical experiments in Section~\ref{sec:exp} illustrate this behavior:
the work per element of the algorithm is bounded on all the inputs we tested, including inputs constructed to be hard for the existing methods, on which their work per element grows with the size.

\paragraph{Notation.}
For $t\in\R$, $(t)_+:=\max(t,0)$. For a finite set $S$, $|S|$ denotes its number of elements. The $i$-th row of a matrix $Y$ is denoted by $y_i:=(y_{i,j})_{j=1}^m\in\R^m$,
and $\|\cdot\|_1$ and $\|\cdot\|_\infty$ are the usual $\ell_1$ and $\ell_\infty$ norms on $\R^m$,
so that $\norm{X}=\sum_{i=1}^n\|x_i\|_\infty$. The dual norm of the $\ell_{1,\infty}$ norm is the $\ell_{\infty,1}$ norm $\dnorm{X}:=\max_{i=1,\ldots,n}\|x_i\|_1$. We 
note that conventions vary in the literature: some authors exchange the roles of rows and columns,
and some authors call $\ell_{\infty,1}$ what we call $\ell_{1,\infty}$, and vice versa \cite{cha19,bej22}.
Complexities are expressed in the real-number model of computation, in which an arithmetic operation or a comparison on real numbers has unit cost.

\paragraph{Reduction to the nonnegative case.} If $\norm{Y}\leq s$, then $P_{\B_s}(Y)=Y$. Moreover, $\B_s$ is invariant under sign changes of the elements, so that, with elementwise operations,
\begin{equation}
P_{\B_s}(Y)=\sign(Y)\odot P_{\B_s}(|Y|),\label{eq:sign}
\end{equation}
and $P_{\B_s}(|Y|)$ has nonnegative elements. Both the test $\norm{Y}\leq s$ and the reduction \eqref{eq:sign} cost $\cO(nm)$ operations. Therefore, in Sections~\ref{sec:charac}--\ref{sec:analysis}, we make the following assumption:
\begin{equation}
\mbox{All elements of $Y$ are nonnegative and } \norm{Y}>s>0.\label{eq:assum}
\end{equation}

\section{Related work}\label{sec:related}

\paragraph{Projection onto the $\ell_1$ ball and the simplex.} When $m=1$, \eqref{eq:pb} is the projection of a vector of $\R^n$ onto the $\ell_1$ ball, which reduces to the projection onto the simplex. The classical algorithm sorts the elements, with complexity $\cO(n\log n)$ \cite{hel74}. Linear-time algorithms are based on median finding: a candidate threshold is tested and half of the elements are discarded at every step \cite{bru84,mac89,kiw08}; see also \cite{duc08} for a randomized variant with expected linear time, \cite{mic86} for an active-set algorithm,
and \cite{con16} for a review and an algorithm that is fast in practice.
The algorithm proposed in this paper can be viewed as an extension of the median-based breakpoint search to the matrix setting, in which the equation to solve involves $n$ functions that are themselves defined implicitly.

\paragraph{Algorithms for the $\ell_{1,\infty}$ ball.} Quattoni et al.~\cite{qua09} derived the optimality conditions recalled in Section~\ref{sec:charac} and proposed the first exact algorithm: the rows are sorted, the breakpoints of a piecewise affine function are merged into a single sorted list, and this list is scanned. The complexity is $\cO\big(nm\log(nm)\big)$.

Several methods are based on a root search for a scalar equation, equivalent to the equation $\Phi(\lambda)=s$ of Section~\ref{sec:charac}. Sra \cite{sra11,sra12} proposed a generic approach for projecting onto $\ell_{1,q}$ balls, based on root finding with bisection-type methods; the projection is obtained up to a prescribed accuracy.
Chau, Wohlberg, and Rodriguez proposed
root-search algorithms of Steffensen type \cite{cha18} and then of Newton type, with an approximate derivative \cite{cha19}. Every iteration requires projecting rows onto an $\ell_1$ ball. The algorithms are equipped with an inexpensive initial guess and with a pruning of the rows that are known to be set to zero, and they are stopped according to a tolerance.

B\'ejar, Dokmani\'c, and Vidal \cite{bej22} studied
the proximity operator of the dual norm (which is called $\ell_{1,\infty}$ in their paper and $\ell_{\infty,1}$ here), which is equivalent to the projection \eqref{eq:pb} by the Moreau identity. Their algorithm starts from a lower bound on $\ls$ and alternates between the projection of rows onto the $\ell_1$ ball of radius $\lambda$ and a closed-form update of $\lambda$, which generates an increasing sequence. The algorithm is exact, without any tolerance, and it is proved to terminate after at most $nm$ iterations, although far fewer iterations are observed in practice.
Two implementations are proposed: one in which the rows are sorted,
with an expected complexity of $\cO(nm\log m)$ dominated by the sorting operations,
and an active-set one, in the spirit of Michelot's algorithm \cite{mic86}.
Lower bounds on $\ls$ are also derived, to discard in advance rows that are set to zero.
Chu et al.~\cite{chu20} proposed a semismooth Newton algorithm applied to the system of optimality conditions, whose unknowns are $\lambda$ and the clipping levels of the rows. They showed that it amounts to updating $\lambda$ by a Newton-type step for the equation $\Phi(\lambda)=s$ and then every clipping level by an explicit formula,
so that, unlike in \cite{cha19}, no projection onto an $\ell_1$ ball has to be computed exactly.
The cost per iteration is $\cO(nm)$, and the algorithm is proved to terminate after a number of iterations of order at most $nm$, which gives a worst-case complexity of $\cO(n^2m^2)$.
Perez, Condat, and Barlaud \cite{per24} proposed an algorithm that uses heaps instead of sorting, with worst-case complexity $\cO\big(nm+J\log(nm)\big)$,
where $J$ is roughly the number of elements of the solution that are not modified;
$J$ is small when the solution is very sparse, but it can be of order $nm$.

These algorithms are efficient in practice, but, to the best of our knowledge, none of them comes with
a worst-case complexity bound better than $\cO\big(nm\log(nm)\big)$.

\paragraph{Prune-and-search.} The strategy of testing a well-chosen candidate to discard a constant fraction of the data at every step, which yields linear-time algorithms, is known as prune-and-search; besides selection \cite{blu73} and the quadratic knapsack problems mentioned above, it was used by Megiddo \cite{meg83} for linear programming in fixed dimension, and by Dyer \cite{dye84} and Zemel \cite{zem84} for the linear multiple-choice knapsack problem. Our algorithm is in this spirit: the candidate is a weighted median of pivots computed independently in every row.

\section{Characterization of the projection}\label{sec:charac}

We suppose that \eqref{eq:assum} holds. It is convenient to append a virtual zero element to every row: we set
\begin{equation}
\J:=\{0,1,\ldots,m\}\quad\mbox{and}\quad y_{i,0}:=0,\quad i=1,\ldots,n.
\end{equation}
For every $i=1,\ldots,n$, let $M_i:=\max_{j\in\J} y_{i,j}=\|y_i\|_\infty$ and let $\varphi_i:\R\rightarrow [0,+\infty)$ be defined by
\begin{equation}
\varphi_i(\mu):=\sum_{j\in\J} (y_{i,j}-\mu)_+.
\end{equation}
The function $\varphi_i$ is continuous, convex, piecewise affine, equal to zero on $[M_i,+\infty)$, strictly decreasing on $(-\infty,M_i]$, and it tends to $+\infty$ at $-\infty$. Therefore, its restriction to $(-\infty,M_i]$ is a bijection onto $[0,+\infty)$, and we denote by
\begin{equation}
\nu_i:[0,+\infty)\rightarrow(-\infty,M_i]
\end{equation}
its inverse.
Thus, $\nu_i$ is continuous and strictly decreasing,
$\nu_i(0)=M_i$, and, for every $\lambda\geq 0$ and $\mu\leq M_i$,
\begin{equation}
\varphi_i\big(\nu_i(\lambda)\big)=\lambda\quad\mbox{and}\quad \nu_i\big(\varphi_i(\mu)\big)=\mu.\label{eq:inv}
\end{equation}
Since $\varphi_i(0)=\|y_i\|_1$, we have $\nu_i(\lambda)\leq 0$ if and only if $\lambda\geq \|y_i\|_1$. Finally, we define, for every $\lambda\geq 0$,
\begin{equation}
\mu_i(\lambda):=\big(\nu_i(\lambda)\big)_+\quad\mbox{and}\quad \Phi(\lambda):=\sum_{i=1}^n \mu_i(\lambda).
\end{equation}

\begin{lemma}\label{lem:Phi}
The function $\Phi$ is continuous and nonincreasing on $[0,+\infty)$, with $\Phi(0)=\norm{Y}$ and $\Phi(\lambda)=0$ for every $\lambda\geq\Lambda:=\dnorm{Y}$. Moreover, $\Phi$ is strictly decreasing on $[0,\Lambda]$. Consequently, there exists a unique $\ls\in(0,\Lambda)$ such that $\Phi(\ls)=s$. In addition, for every $\lambda\geq 0$, $\Phi(\lambda)\geq s$ implies $\lambda\leq\ls$, and $\Phi(\lambda)<s$ implies $\lambda>\ls$.
\end{lemma}
\begin{proof}
Every $\mu_i$ is continuous and nonincreasing, $\mu_i(0)=M_i$, and $\mu_i(\lambda)=0$ if and only if $\lambda\geq\|y_i\|_1$. Let $i_0$ be such that $\|y_{i_0}\|_1=\Lambda$; we have $\Lambda>0$ because $Y\neq 0$. On $[0,\Lambda]$, $\mu_{i_0}=\nu_{i_0}$ is strictly decreasing, and so is $\Phi$. Since $\Phi(0)=\norm{Y}>s>0=\Phi(\Lambda)$, the existence and uniqueness of $\ls$ follow. For the last statement, if $\lambda>\ls$, then $\Phi(\lambda)\leq\Phi\big(\min(\lambda,\Lambda)\big)<\Phi(\ls)=s$, because $\ls<\Lambda$ and $\Phi$ is strictly decreasing on $[0,\Lambda]$; and if $\lambda\leq\ls$, then $\Phi(\lambda)\geq\Phi(\ls)=s$.
\end{proof}

The following characterization is known \cite{qua09}; we give a short proof for completeness.

\begin{proposition}\label{prop:charac}
Suppose that \eqref{eq:assum} holds and let $\ls$ be as defined in Lemma~\ref{lem:Phi}.
Then the elements of $X^\star:=P_{\B_s}(Y)$ are
\begin{equation}
x^\star_{i,j}=\min\!\big(y_{i,j},\mu_i(\ls)\big),\quad i=1,\ldots,n,\ j=1,\ldots,m.\label{eq:sol}
\end{equation}
\end{proposition}
\begin{proof}
Let $\mu_i^\star:=\mu_i(\ls)$ and let $X^\star$ be defined by \eqref{eq:sol}. Since $0\leq \mu_i^\star\leq M_i$, we have $\|x_i^\star\|_\infty=\mu_i^\star$, so that $\norm{X^\star}=\Phi(\ls)=s$ and $X^\star\in\B_s$. Let $R:=Y-X^\star$; its elements are $r_{i,j}=(y_{i,j}-\mu_i^\star)_+\geq 0$. If $\mu_i^\star>0$, then $\mu_i^\star=\nu_i(\ls)$ and $\|r_i\|_1=\varphi_i(\mu_i^\star)=\ls$. If $\mu_i^\star=0$, then $\|r_i\|_1=\|y_i\|_1\leq\ls$. Moreover, $r_{i,j}>0$ implies $x^\star_{i,j}=\mu_i^\star$, so that $\langle r_i,x_i^\star\rangle=\mu_i^\star\|r_i\|_1=\mu_i^\star\ls$ in both cases. Hence, $\langle R,X^\star\rangle=\ls\sum_{i=1}^n\mu_i^\star=\ls s$. On the other hand, for every $Z\in\B_s$,
\begin{equation*}
\langle R,Z\rangle=\sum_{i=1}^n\langle r_i,z_i\rangle\leq\sum_{i=1}^n\|r_i\|_1\|z_i\|_\infty\leq\ls\norm{Z}\leq\ls s.
\end{equation*}
Thus, $\langle Y-X^\star,Z-X^\star\rangle\leq 0$ for every $Z\in\B_s$, which characterizes $X^\star=P_{\B_s}(Y)$.
\end{proof}

In words, $Y$ is clipped row-wise: \emph{the same $\ell_1$ mass $\ls$ is removed from every row that is not set to zero}, and the rows $y_i$ with $\|y_i\|_1\leq\ls$ are set to zero. Once $\ls$ is known, $X^\star$ is obtained in $\cO(nm)$ operations, using any linear-time algorithm for the projection onto the simplex to compute every $\mu_i(\ls)$.
Thus, the whole difficulty lies in solving the scalar equation $\Phi(\lambda)=s$.

\begin{figure}[t]
\centering
\begin{tikzpicture}[x=0.415cm,y=0.235cm,font=\footnotesize]
  \draw[black!60] (-0.5,0)--(-0.5,19);
  \foreach \v in {0,5,10,15} \draw[black!60] (-0.5,\v)--(-0.75,\v) node[left,inner sep=1.5pt]{\scriptsize\v};
  \begin{scope}[xshift=0.0000cm]
    \foreach \j/\v/\w in {1/12/7, 2/10/7, 3/15/7, 4/5/5} {
      \fill[colC!18] (\j-0.4,\w) rectangle (\j+0.4,\v);
      \fill[pattern=north east lines,pattern color=colC] (\j-0.4,\w) rectangle (\j+0.4,\v);
      \fill[colA!55] (\j-0.4,0) rectangle (\j+0.4,\w);
      \draw[line width=0.4pt] (\j-0.4,0) rectangle (\j+0.4,\v);
    }
    \draw[line width=0.5pt] (0.2,0)--(4.8,0);
    \draw[dashed,line width=0.7pt] (0.2,7)--(5.1,7);
    \foreach \j/\v in {1/12, 2/10, 3/15, 4/5} \node[above,inner sep=1pt,fill=white,yshift=1pt] at (\j,\v) {\scriptsize\v};
    \node[anchor=base] at (2.5,-2.2) {$i=1$};
    \node[anchor=base] at (2.5,-4.4) {$\mu_1(\ls)=7$};
    \node[anchor=base] at (2.5,-6.6) {removed: $16$};
  \end{scope}
  \begin{scope}[xshift=2.7805cm]
    \foreach \j/\v/\w in {1/2/0, 2/1/0, 3/4/0, 4/5/0} {
      \fill[colC!18] (\j-0.4,\w) rectangle (\j+0.4,\v);
      \fill[pattern=north east lines,pattern color=colC] (\j-0.4,\w) rectangle (\j+0.4,\v);
      \fill[colA!55] (\j-0.4,0) rectangle (\j+0.4,\w);
      \draw[line width=0.4pt] (\j-0.4,0) rectangle (\j+0.4,\v);
    }
    \draw[line width=0.5pt] (0.2,0)--(4.8,0);
    \draw[dashed,line width=0.7pt] (0.2,0)--(5.1,0);
    \foreach \j/\v in {1/2, 2/1, 3/4, 4/5} \node[above,inner sep=1pt,fill=white,yshift=1pt] at (\j,\v) {\scriptsize\v};
    \node[anchor=base] at (2.5,-2.2) {$i=2$};
    \node[anchor=base] at (2.5,-4.4) {$\mu_2(\ls)=0$};
    \node[anchor=base] at (2.5,-6.6) {$\|y_2\|_1=12$};
  \end{scope}
  \begin{scope}[xshift=5.5610cm]
    \foreach \j/\v/\w in {1/17/7, 2/13/7, 3/2/2, 4/3/3} {
      \fill[colC!18] (\j-0.4,\w) rectangle (\j+0.4,\v);
      \fill[pattern=north east lines,pattern color=colC] (\j-0.4,\w) rectangle (\j+0.4,\v);
      \fill[colA!55] (\j-0.4,0) rectangle (\j+0.4,\w);
      \draw[line width=0.4pt] (\j-0.4,0) rectangle (\j+0.4,\v);
    }
    \draw[line width=0.5pt] (0.2,0)--(4.8,0);
    \draw[dashed,line width=0.7pt] (0.2,7)--(5.1,7);
    \foreach \j/\v in {1/17, 2/13, 3/2, 4/3} \node[above,inner sep=1pt,fill=white,yshift=1pt] at (\j,\v) {\scriptsize\v};
    \node[anchor=base] at (2.5,-2.2) {$i=3$};
    \node[anchor=base] at (2.5,-4.4) {$\mu_3(\ls)=7$};
    \node[anchor=base] at (2.5,-6.6) {removed: $16$};
  \end{scope}
  \begin{scope}[xshift=8.3415cm]
    \foreach \j/\v/\w in {1/9/6, 2/5/5, 3/18/6, 4/7/6} {
      \fill[colC!18] (\j-0.4,\w) rectangle (\j+0.4,\v);
      \fill[pattern=north east lines,pattern color=colC] (\j-0.4,\w) rectangle (\j+0.4,\v);
      \fill[colA!55] (\j-0.4,0) rectangle (\j+0.4,\w);
      \draw[line width=0.4pt] (\j-0.4,0) rectangle (\j+0.4,\v);
    }
    \draw[line width=0.5pt] (0.2,0)--(4.8,0);
    \draw[dashed,line width=0.7pt] (0.2,6)--(5.1,6);
    \foreach \j/\v in {1/9, 2/5, 3/18, 4/7} \node[above,inner sep=1pt,fill=white,yshift=1pt] at (\j,\v) {\scriptsize\v};
    \node[anchor=base] at (2.5,-2.2) {$i=4$};
    \node[anchor=base] at (2.5,-4.4) {$\mu_4(\ls)=6$};
    \node[anchor=base] at (2.5,-6.6) {removed: $16$};
  \end{scope}
  \begin{scope}[xshift=11.1220cm]
    \foreach \j/\v/\w in {1/18/9, 2/3/3, 3/4/4, 4/16/9} {
      \fill[colC!18] (\j-0.4,\w) rectangle (\j+0.4,\v);
      \fill[pattern=north east lines,pattern color=colC] (\j-0.4,\w) rectangle (\j+0.4,\v);
      \fill[colA!55] (\j-0.4,0) rectangle (\j+0.4,\w);
      \draw[line width=0.4pt] (\j-0.4,0) rectangle (\j+0.4,\v);
    }
    \draw[line width=0.5pt] (0.2,0)--(4.8,0);
    \draw[dashed,line width=0.7pt] (0.2,9)--(5.1,9);
    \foreach \j/\v in {1/18, 2/3, 3/4, 4/16} \node[above,inner sep=1pt,fill=white,yshift=1pt] at (\j,\v) {\scriptsize\v};
    \node[anchor=base] at (2.5,-2.2) {$i=5$};
    \node[anchor=base] at (2.5,-4.4) {$\mu_5(\ls)=9$};
    \node[anchor=base] at (2.5,-6.6) {removed: $16$};
  \end{scope}
\end{tikzpicture}
\caption{Projection onto $\B_s$ of the matrix $Y$ in \eqref{eq:ex}, with $s=29$. Every group of bars represents a row $y_i$ of $Y$, with $j=1,\ldots,4$ from left to right. The dashed line is the clipping level $\mu_i(\ls)$.
The solid part of the bars is the solution $X^\star$, and the hatched part is $Y-X^\star$. We have $\ls=16$: the same $\ell_1$ mass $16$ is removed from rows $1$, $3$, $4$, and $5$,
whereas the second row, whose $\ell_1$ norm is $12\leq\ls$, is set to zero.}\label{fig:sol}
\end{figure}
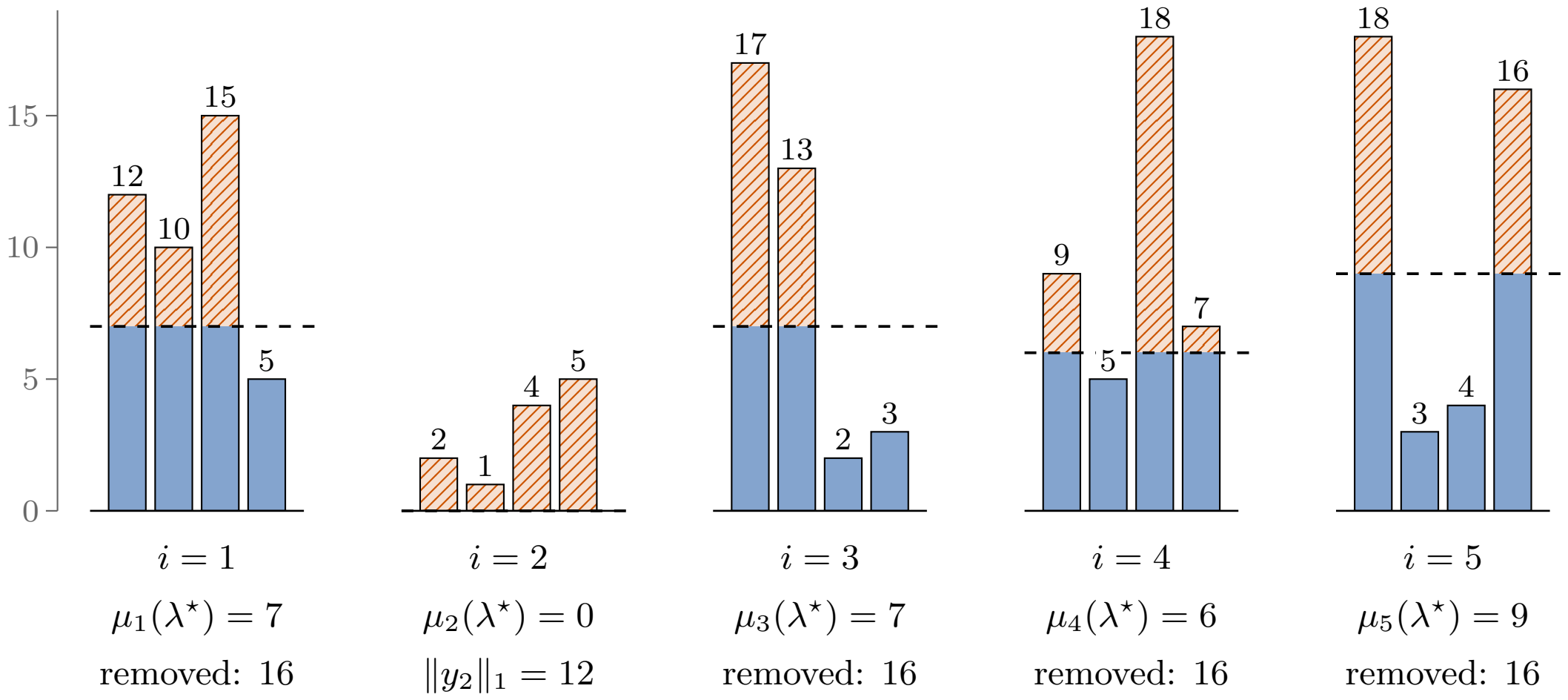

As a running example, we consider the following matrix $Y$ and radius $s$, shown with the projection of $Y$ onto $\B_s$:
\begin{equation}
Y=\begin{pmatrix}
12&10&15&5\\
2&1&4&5\\
17&13&2&3\\
9&5&18&7\\
18&3&4&16
\end{pmatrix},\quad s=29\qquad\longrightarrow\qquad
P_{\B_s}(Y)=\begin{pmatrix}
7&7&7&5\\
0&0&0&0\\
7&7&2&3\\
6&5&6&6\\
9&3&4&9
\end{pmatrix}.\label{eq:ex}
\end{equation}
Here, $n=5$, $m=4$, and $\norm{Y}=73$. We have $\ls=16$, and the clipping levels $\mu_i(\ls)$ are $7$, $0$, $7$, $6$, and $9$ for $i=1,\ldots,5$, respectively;
see Figure~\ref{fig:sol}.

\begin{remark}\label{rem:bp}
One can show that $\nu_i(\lambda)=\max_{q=1,\ldots,m+1}(S_{i,q}-\lambda)/q$, where $S_{i,q}$ is the sum of the $q$ largest elements of $(y_{i,j})_{j\in\J}$. Hence, $\Phi$ is convex and piecewise affine, with at most $nm$ breakpoints.
The sorting-based algorithm of \cite{qua09} computes these breakpoints explicitly, which requires, in general, sorting within the rows, in $\cO(nm\log m)$ operations, and merging across the rows, in $\cO(nm\log n)$ operations; hence the complexity $\cO\big(nm\log(nm)\big)$. The algorithm of \cite{per24} uses heaps instead, from which the breakpoints are extracted in order, only as far as needed; hence its complexity $\cO\big(nm+J\log(nm)\big)$.
We avoid both operations: only the root of $\Phi-s$ is needed, not the order of the breakpoints.
\end{remark}

\section{Proposed algorithm}\label{sec:algo}

\subsection{Principle}

The algorithm maintains an interval $[\lo,\hi]$ containing $\ls$ and, for every row $i$, a partition of the index set $\J$ into three sets:
\begin{itemize}
\item $A_i$, the indices of the elements known to be \emph{above} the clipping level: $y_{i,j}\geq\nu_i(\ls)$;
\item $D_i$, the indices of the elements known to be \emph{below} it: $y_{i,j}\leq\nu_i(\ls)$;
\item $C_i$, the \emph{candidates}, whose status is not yet determined.
\end{itemize}
The set $A_i$ is represented only by its size $k_i:=|A_i|$ and the sum $\sigma_i:=\sum_{j\in A_i}y_{i,j}$, and the elements of $D_i$ are simply discarded.
The position of the virtual index $0$ indicates whether the row vanishes:
if $0\in A_i$, then $\nu_i(\ls)\leq 0$ and the $i$-th row of the solution is zero; if $0\in D_i$, then $\nu_i(\ls)\geq 0$. We define, for every $i$, the function
\begin{equation}
\psi_i(\nu):=\sigma_i-k_i\nu+\sum_{j\in C_i}(y_{i,j}-\nu)_+,\quad\nu\in\R,\label{eq:psi}
\end{equation}
which can be evaluated in $\cO(|C_i|+1)$ operations. We will see that $\psi_i$ coincides with $\varphi_i$ where it matters. We denote by $\U:=\{i\ :\ C_i\neq\emptyset\}$ the set of \emph{unresolved} rows and by $W:=\sum_{i\in\U}|C_i|$ the total number of candidates.

A row $i$ is \emph{resolved} when $C_i=\emptyset$. In that case, $\nu_i(\lambda)=(\sigma_i-\lambda)/k_i$ for every $\lambda\in[\lo,\hi]$: on this interval, $\mu_i$ is either zero (if $0\in A_i$) or an affine function (if $0\in D_i$). The key point is that a sum of affine functions is an affine function, so that the contribution to $\Phi$ of all resolved rows is stored in two numbers $\alpha$ and $\beta$:
\begin{equation}
\sum_{i\notin\U}\mu_i(\lambda)=\alpha-\beta\lambda,\quad\forall\lambda\in[\lo,\hi].
\end{equation}
Consequently, the resolved rows incur no cost in the subsequent rounds.

Every round consists of the following steps.
\begin{enumerate}
\item \emph{Row pivots.} For every $i\in\U$,
we compute the median $p_i$ of the candidates $(y_{i,j})_{j\in C_i}$, in which equal values are counted with their multiplicity,
and the value $\lambda_i:=\psi_i(p_i)$. We will see that $\lambda_i=\varphi_i(p_i)$; that is, $\lambda_i$ is the value of $\lambda$ for which the clipping level $\nu_i(\lambda)$ of the row is exactly $p_i$.
\item \emph{Global pivot.} We compute a weighted median $\lh$ of the values $(\lambda_i)_{i\in\U}$ with weights $(|C_i|)_{i\in\U}$.
\item \emph{Evaluation.} For every $i\in\U$, we compute the unique root $\nh_i$ of the equation $\psi_i(\nu)=\lh$; we will see that $\nh_i=\nu_i(\lh)$. This gives the value $\Phi(\lh)=\alpha-\beta\lh+\sum_{i\in\U}(\nh_i)_+$.
\item \emph{Pruning.} If $\Phi(\lh)\geq s$, then $\ls\geq\lh$, so that $\nu_i(\ls)\leq\nh_i$: in every unresolved row, the candidates such that $y_{i,j}\geq\nh_i$ are moved to $A_i$. Otherwise, $\ls<\lh$ and $\nu_i(\ls)\geq\nh_i$: the candidates such that $y_{i,j}\leq\nh_i$ are moved to $D_i$.
\item \emph{Aggregation.} The rows that have become resolved are removed from $\U$ and their contribution is added to $(\alpha,\beta)$.
\end{enumerate}
The weighted median guarantees that, whatever the outcome of the test in Step~4,
the rows for which the pivot $p_i$ is on the favorable side of $\nh_i$ contain at least half of the candidates, and, in each of these rows, at least half of the candidates are removed.
Thus, $W$ decreases by at least one fourth at every round. The algorithm stops when $W=0$; then $\Phi(\lambda)=\alpha-\beta\lambda$ on $[\lo,\hi]$ and $\ls=(\alpha-s)/\beta$.

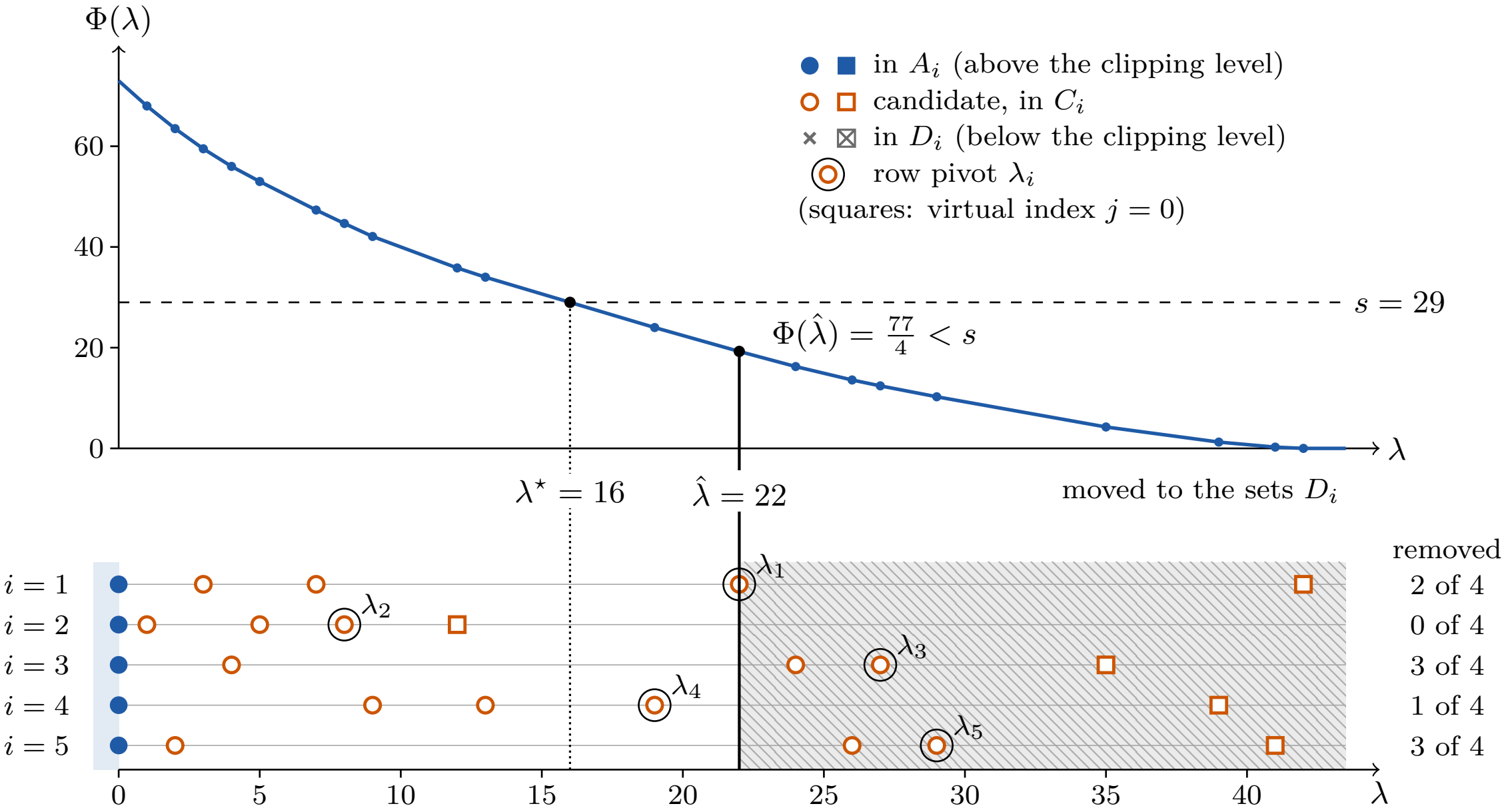
\begin{figure}[t]
\centering
\begin{tikzpicture}[x=0.28cm,y=1cm,font=\footnotesize]
  \fill[zoneD] (22,-2.24) rectangle (43.5,-0.18);
  \fill[toD] (22,-2.24) rectangle (43.5,-0.18);
  \fill[zoneA] (-0.9,-2.24) rectangle (0,-0.18);
  \draw[black!35,line width=0.3pt] (0,-0.40)--(43.5,-0.40);
  \node[left,inner sep=1pt] at (-1.6,-0.40) {\scriptsize $i=1$};
  \draw[black!35,line width=0.3pt] (0,-0.80)--(43.5,-0.80);
  \node[left,inner sep=1pt] at (-1.6,-0.80) {\scriptsize $i=2$};
  \draw[black!35,line width=0.3pt] (0,-1.20)--(43.5,-1.20);
  \node[left,inner sep=1pt] at (-1.6,-1.20) {\scriptsize $i=3$};
  \draw[black!35,line width=0.3pt] (0,-1.60)--(43.5,-1.60);
  \node[left,inner sep=1pt] at (-1.6,-1.60) {\scriptsize $i=4$};
  \draw[black!35,line width=0.3pt] (0,-2.00)--(43.5,-2.00);
  \node[left,inner sep=1pt] at (-1.6,-2.00) {\scriptsize $i=5$};
  \foreach \x/\y in {0/-0.40, 0/-0.80, 0/-1.20, 0/-1.60, 0/-2.00} \node[elA] at (\x,\y) {};
  \foreach \x/\y in {3/-0.40, 7/-0.40, 22/-0.40, 1/-0.80, 5/-0.80, 8/-0.80, 4/-1.20, 24/-1.20, 27/-1.20, 9/-1.60, 13/-1.60, 19/-1.60, 2/-2.00, 26/-2.00, 29/-2.00} \node[elC] at (\x,\y) {};
  \foreach \x/\y in {42/-0.40, 12/-0.80, 35/-1.20, 39/-1.60, 41/-2.00} \node[zeC] at (\x,\y) {};
  \foreach \x/\y in {22/-0.40, 8/-0.80, 27/-1.20, 19/-1.60, 29/-2.00} \node[piv] at (\x,\y) {};
  \node[above right,inner sep=1.2pt] at (22.4,-0.38) {\scriptsize $\lambda_1$};
  \node[above right,inner sep=1.2pt] at (8.4,-0.78) {\scriptsize $\lambda_2$};
  \node[above right,inner sep=1.2pt] at (27.4,-1.18) {\scriptsize $\lambda_3$};
  \node[above right,inner sep=1.2pt] at (19.4,-1.58) {\scriptsize $\lambda_4$};
  \node[above right,inner sep=1.2pt] at (29.4,-1.98) {\scriptsize $\lambda_5$};
  \node[anchor=base] at (47.1,-0.14) {\scriptsize removed};
  \node at (47.1,-0.40) {\scriptsize $2$ of $4$};
  \node at (47.1,-0.80) {\scriptsize $0$ of $4$};
  \node at (47.1,-1.20) {\scriptsize $3$ of $4$};
  \node at (47.1,-1.60) {\scriptsize $1$ of $4$};
  \node at (47.1,-2.00) {\scriptsize $3$ of $4$};
  \draw[line width=0.5pt,->] (0,-2.24)--(44.7,-2.24) node[below,inner sep=3pt]{$\lambda$};
  \foreach \t in {0,5,10,15,20,25,30,35,40} \draw[line width=0.5pt] (\t,-2.24)--(\t,-2.32) node[below,inner sep=2pt]{\scriptsize\t};
  \draw[line width=0.5pt,->] (0,0.95)--(44.7,0.95) node[right,inner sep=2pt]{$\lambda$};
  \draw[line width=0.5pt,->] (0,0.95)--(0,4.95) node[above,inner sep=2pt]{$\Phi(\lambda)$};
  \foreach \v in {0,20,40,60} \draw[line width=0.5pt] (0,{0.95+0.05*\v})--(-0.3,{0.95+0.05*\v}) node[left,inner sep=1.5pt]{\scriptsize\v};
  \draw[dashed,line width=0.5pt] (0,2.400)--(43.5,2.400) node[right,inner sep=2pt]{$s=29$};
  \draw[colA,line width=1pt,line join=round] (0,4.6000) -- (1,4.3500) -- (2,4.1250) -- (3,3.9250) -- (4,3.7500) -- (5,3.6000) -- (7,3.3167) -- (8,3.1833) -- (9,3.0542) -- (12,2.7417) -- (13,2.6500) -- (19,2.1500) -- (22,1.9125) -- (24,1.7625) -- (26,1.6292) -- (27,1.5708) -- (29,1.4625) -- (35,1.1625) -- (39,1.0125) -- (41,0.9625) -- (42,0.9500) -- (43.5,0.9500);
  \foreach \x/\y in {1/4.3500, 2/4.1250, 3/3.9250, 4/3.7500, 5/3.6000, 7/3.3167, 8/3.1833, 9/3.0542, 12/2.7417, 13/2.6500, 19/2.1500, 22/1.9125, 24/1.7625, 26/1.6292, 27/1.5708, 29/1.4625, 35/1.1625, 39/1.0125, 41/0.9625, 42/0.9500} \fill[colA] (\x,\y) circle[radius=1.3pt];
  \draw[densely dotted,line width=0.6pt] (16,-2.24)--(16,2.400);
  \draw[line width=0.8pt] (22,-2.24)--(22,1.913);
  \fill (16,2.400) circle[radius=1.6pt];
  \fill (22,1.913) circle[radius=1.6pt];
  \node[anchor=west,inner sep=1pt] at (23,2.087) {$\Phi(\lh)=\tfrac{77}{4}<s$};
  \node[fill=white,inner sep=1.5pt] at (16,0.53) {$\ls=16$};
  \node[fill=white,inner sep=1.5pt] at (22,0.53) {$\lh=22$};
  \node[anchor=east,inner sep=1.5pt] at (43.5,0.53) {\scriptsize moved to the sets $D_i$};
  \node[elA] at (24.5,4.75) {}; \node[zeA] at (25.8,4.75) {}; \node[right,inner sep=1pt] at (26.6,4.75) {\scriptsize in $A_i$ (above the clipping level)};
  \node[elC] at (24.5,4.39) {}; \node[zeC] at (25.8,4.39) {}; \node[right,inner sep=1pt] at (26.6,4.39) {\scriptsize candidate, in $C_i$};
  \node[elD] at (24.5,4.03) {}; \node[zeD] at (25.8,4.03) {}; \node[right,inner sep=1pt] at (26.6,4.03) {\scriptsize in $D_i$ (below the clipping level)};
  \node[elC] at (25.15,3.67) {}; \node[piv] at (25.15,3.67) {}; \node[right,inner sep=1pt] at (26.6,3.67) {\scriptsize row pivot $\lambda_i$};
  \node[right,inner sep=1pt] at (23.9,3.31) {\scriptsize (squares: virtual index $j=0$)};
\end{tikzpicture}
\caption{First round of Algorithm~\ref{algo:main} on the example \eqref{eq:ex}. Top: the function $\Phi$, with its breakpoints, and the root $\ls=16$ of the equation $\Phi(\lambda)=s$. Bottom: in row $i$, every index $j\in\J$ is represented by the point $b_{i,j}=\varphi_i(y_{i,j})$. The points at $\lambda=0$ correspond to the largest element of every row,
which is put in $A_i$ at initialization;
the other $W=20$ points are the candidates. The pivots are $(\lambda_i)_{i=1}^5=(22,8,27,19,29)$, with equal weights $|C_i|=4$, so that $\lh=22$. Since $\Phi(\lh)=\frac{77}{4}<s$, we have $\ls<\lh$, and the $9$ candidates such that $b_{i,j}\geq\lh$ (hatched area) are moved to the sets $D_i$.
The rows such that $\lambda_i\geq\lh$, namely rows $1$, $3$, and $5$, contain
at least half of the candidates, and each of them loses at least half of its candidates.}\label{fig:round1}
\end{figure}

\begin{figure}[!t]
\centering
\begin{tikzpicture}[x=0.28cm,y=1cm,font=\footnotesize]
  \node[right,inner sep=0pt] at (-4.6,0.52) {\textbf{Round 2:} $W=11$, $\lh=8$, $\Phi(\lh)=\tfrac{134}{3}\geq s$, hence $\lo\leftarrow8$};
  \fill[zoneA] (-0.9,-2.24) rectangle (0,-0.18);
  \fill[zoneD] (22,-2.24) rectangle (43.5,-0.18);
  \fill[zoneA] (0,-2.24) rectangle (8,-0.18);
  \fill[toA] (0,-2.24) rectangle (8,-0.18);
  \draw[black!35,line width=0.3pt] (0,-0.40)--(43.5,-0.40);
  \node[left,inner sep=1pt] at (-1.6,-0.40) {\scriptsize $i=1$};
  \draw[black!35,line width=0.3pt] (0,-0.80)--(43.5,-0.80);
  \node[left,inner sep=1pt] at (-1.6,-0.80) {\scriptsize $i=2$};
  \draw[black!35,line width=0.3pt] (0,-1.20)--(43.5,-1.20);
  \node[left,inner sep=1pt] at (-1.6,-1.20) {\scriptsize $i=3$};
  \draw[black!35,line width=0.3pt] (0,-1.60)--(43.5,-1.60);
  \node[left,inner sep=1pt] at (-1.6,-1.60) {\scriptsize $i=4$};
  \draw[black!35,line width=0.3pt] (0,-2.00)--(43.5,-2.00);
  \node[left,inner sep=1pt] at (-1.6,-2.00) {\scriptsize $i=5$};
  \foreach \x/\y in {22/-0.40, 24/-1.20, 27/-1.20, 26/-2.00, 29/-2.00} \node[elD] at (\x,\y) {};
  \foreach \x/\y in {42/-0.40, 35/-1.20, 39/-1.60, 41/-2.00} \node[zeD] at (\x,\y) {};
  \foreach \x/\y in {0/-0.40, 0/-0.80, 0/-1.20, 0/-1.60, 0/-2.00} \node[elA] at (\x,\y) {};
  \foreach \x/\y in {3/-0.40, 7/-0.40, 1/-0.80, 5/-0.80, 8/-0.80, 4/-1.20, 9/-1.60, 13/-1.60, 19/-1.60, 2/-2.00} \node[elC] at (\x,\y) {};
  \foreach \x/\y in {12/-0.80} \node[zeC] at (\x,\y) {};
  \foreach \x/\y in {7/-0.40, 8/-0.80, 4/-1.20, 13/-1.60, 2/-2.00} \node[piv] at (\x,\y) {};
  \draw[densely dotted,line width=0.6pt] (16,-2.24)--(16,-0.18);
  \draw[line width=0.8pt] (8,-2.24)--(8,-0.18);
  \draw[line width=0.5pt,->] (0,-2.24)--(44.7,-2.24);
  \foreach \t in {0,5,10,15,20,25,30,35,40} \draw[line width=0.5pt] (\t,-2.24)--(\t,-2.32);
  \node[inner sep=1pt] at (0,0.04) {\scriptsize $\lo$};
  \node[inner sep=1pt] at (22,0.04) {\scriptsize $\hi$};
  \node[inner sep=1pt] at (8,0.04) {\scriptsize $\lh$};
  \node[right,inner sep=0pt] at (-4.6,-2.93) {\textbf{Round 3:} $W=4$, $\lh=13$, $\Phi(\lh)=34\geq s$, hence $\lo\leftarrow13$};
  \fill[zoneA] (-0.9,-5.69) rectangle (8,-3.63);
  \fill[zoneD] (22,-5.69) rectangle (43.5,-3.63);
  \fill[zoneA] (8,-5.69) rectangle (13,-3.63);
  \fill[toA] (8,-5.69) rectangle (13,-3.63);
  \draw[black!35,line width=0.3pt,densely dotted] (0,-3.85)--(43.5,-3.85);
  \node[left,inner sep=1pt,black!50] at (-1.6,-3.85) {\scriptsize $i=1$};
  \node[right,inner sep=1pt] at (43.9,-3.85) {\scriptsize $\mu_1(\lambda)=(37-\lambda)/3$};
  \draw[black!35,line width=0.3pt] (0,-4.25)--(43.5,-4.25);
  \node[left,inner sep=1pt] at (-1.6,-4.25) {\scriptsize $i=2$};
  \draw[black!35,line width=0.3pt,densely dotted] (0,-4.65)--(43.5,-4.65);
  \node[left,inner sep=1pt,black!50] at (-1.6,-4.65) {\scriptsize $i=3$};
  \node[right,inner sep=1pt] at (43.9,-4.65) {\scriptsize $\mu_3(\lambda)=(30-\lambda)/2$};
  \draw[black!35,line width=0.3pt] (0,-5.05)--(43.5,-5.05);
  \node[left,inner sep=1pt] at (-1.6,-5.05) {\scriptsize $i=4$};
  \draw[black!35,line width=0.3pt,densely dotted] (0,-5.45)--(43.5,-5.45);
  \node[left,inner sep=1pt,black!50] at (-1.6,-5.45) {\scriptsize $i=5$};
  \node[right,inner sep=1pt] at (43.9,-5.45) {\scriptsize $\mu_5(\lambda)=(34-\lambda)/2$};
  \foreach \x/\y in {22/-3.85, 24/-4.65, 27/-4.65, 26/-5.45, 29/-5.45} \node[elD] at (\x,\y) {};
  \foreach \x/\y in {42/-3.85, 35/-4.65, 39/-5.05, 41/-5.45} \node[zeD] at (\x,\y) {};
  \foreach \x/\y in {0/-3.85, 3/-3.85, 7/-3.85, 0/-4.25, 1/-4.25, 5/-4.25, 8/-4.25, 0/-4.65, 4/-4.65, 0/-5.05, 0/-5.45, 2/-5.45} \node[elA] at (\x,\y) {};
  \foreach \x/\y in {9/-5.05, 13/-5.05, 19/-5.05} \node[elC] at (\x,\y) {};
  \foreach \x/\y in {12/-4.25} \node[zeC] at (\x,\y) {};
  \foreach \x/\y in {12/-4.25, 13/-5.05} \node[piv] at (\x,\y) {};
  \draw[densely dotted,line width=0.6pt] (16,-5.69)--(16,-3.63);
  \draw[line width=0.8pt] (13,-5.69)--(13,-3.63);
  \draw[line width=0.5pt,->] (0,-5.69)--(44.7,-5.69);
  \foreach \t in {0,5,10,15,20,25,30,35,40} \draw[line width=0.5pt] (\t,-5.69)--(\t,-5.77);
  \node[inner sep=1pt] at (8,-3.41) {\scriptsize $\lo$};
  \node[inner sep=1pt] at (22,-3.41) {\scriptsize $\hi$};
  \node[inner sep=1pt] at (13,-3.41) {\scriptsize $\lh$};
  \node[right,inner sep=0pt] at (-4.6,-6.38) {\textbf{Round 4:} $W=1$, $\lh=19$, $\Phi(\lh)=24<s$, hence $\hi\leftarrow19$};
  \fill[zoneA] (-0.9,-9.14) rectangle (13,-7.08);
  \fill[zoneD] (22,-9.14) rectangle (43.5,-7.08);
  \fill[zoneD] (19,-9.14) rectangle (22,-7.08);
  \fill[toD] (19,-9.14) rectangle (22,-7.08);
  \draw[black!35,line width=0.3pt,densely dotted] (0,-7.30)--(43.5,-7.30);
  \node[left,inner sep=1pt,black!50] at (-1.6,-7.30) {\scriptsize $i=1$};
  \node[right,inner sep=1pt] at (43.9,-7.30) {\scriptsize $\mu_1(\lambda)=(37-\lambda)/3$};
  \draw[black!35,line width=0.3pt,densely dotted] (0,-7.70)--(43.5,-7.70);
  \node[left,inner sep=1pt,black!50] at (-1.6,-7.70) {\scriptsize $i=2$};
  \node[right,inner sep=1pt] at (43.9,-7.70) {\scriptsize $\mu_2(\lambda)=0$};
  \draw[black!35,line width=0.3pt,densely dotted] (0,-8.10)--(43.5,-8.10);
  \node[left,inner sep=1pt,black!50] at (-1.6,-8.10) {\scriptsize $i=3$};
  \node[right,inner sep=1pt] at (43.9,-8.10) {\scriptsize $\mu_3(\lambda)=(30-\lambda)/2$};
  \draw[black!35,line width=0.3pt] (0,-8.50)--(43.5,-8.50);
  \node[left,inner sep=1pt] at (-1.6,-8.50) {\scriptsize $i=4$};
  \draw[black!35,line width=0.3pt,densely dotted] (0,-8.90)--(43.5,-8.90);
  \node[left,inner sep=1pt,black!50] at (-1.6,-8.90) {\scriptsize $i=5$};
  \node[right,inner sep=1pt] at (43.9,-8.90) {\scriptsize $\mu_5(\lambda)=(34-\lambda)/2$};
  \foreach \x/\y in {22/-7.30, 24/-8.10, 27/-8.10, 26/-8.90, 29/-8.90} \node[elD] at (\x,\y) {};
  \foreach \x/\y in {42/-7.30, 35/-8.10, 39/-8.50, 41/-8.90} \node[zeD] at (\x,\y) {};
  \foreach \x/\y in {0/-7.30, 3/-7.30, 7/-7.30, 0/-7.70, 1/-7.70, 5/-7.70, 8/-7.70, 0/-8.10, 4/-8.10, 0/-8.50, 9/-8.50, 13/-8.50, 0/-8.90, 2/-8.90} \node[elA] at (\x,\y) {};
  \foreach \x/\y in {12/-7.70} \node[zeA] at (\x,\y) {};
  \foreach \x/\y in {19/-8.50} \node[elC] at (\x,\y) {};
  \foreach \x/\y in {19/-8.50} \node[piv] at (\x,\y) {};
  \draw[densely dotted,line width=0.6pt] (16,-9.14)--(16,-7.08);
  \draw[line width=0.8pt] (19,-9.14)--(19,-7.08);
  \draw[line width=0.5pt,->] (0,-9.14)--(44.7,-9.14);
  \foreach \t in {0,5,10,15,20,25,30,35,40} \draw[line width=0.5pt] (\t,-9.14)--(\t,-9.22);
  \node[inner sep=1pt] at (13,-6.86) {\scriptsize $\lo$};
  \node[inner sep=1pt] at (22,-6.86) {\scriptsize $\hi$};
  \node[inner sep=1pt] at (19,-6.86) {\scriptsize $\lh$};
  \node[right,inner sep=0pt] at (-4.6,-9.83) {\textbf{End:} $W=0$ and $\Phi(\lambda)=\alpha-\beta\lambda$ on $[\lo,\hi]=[13,19]$, with $\alpha=\tfrac{167}{3}$, $\beta=\tfrac{5}{3}$; hence $\ls=(\alpha-s)/\beta=16$};
  \fill[zoneA] (-0.9,-12.59) rectangle (13,-10.53);
  \fill[zoneD] (19,-12.59) rectangle (43.5,-10.53);
  \draw[black!35,line width=0.3pt,densely dotted] (0,-10.75)--(43.5,-10.75);
  \node[left,inner sep=1pt,black!50] at (-1.6,-10.75) {\scriptsize $i=1$};
  \node[right,inner sep=1pt] at (43.9,-10.75) {\scriptsize $\mu_1(\lambda)=(37-\lambda)/3$};
  \draw[black!35,line width=0.3pt,densely dotted] (0,-11.15)--(43.5,-11.15);
  \node[left,inner sep=1pt,black!50] at (-1.6,-11.15) {\scriptsize $i=2$};
  \node[right,inner sep=1pt] at (43.9,-11.15) {\scriptsize $\mu_2(\lambda)=0$};
  \draw[black!35,line width=0.3pt,densely dotted] (0,-11.55)--(43.5,-11.55);
  \node[left,inner sep=1pt,black!50] at (-1.6,-11.55) {\scriptsize $i=3$};
  \node[right,inner sep=1pt] at (43.9,-11.55) {\scriptsize $\mu_3(\lambda)=(30-\lambda)/2$};
  \draw[black!35,line width=0.3pt,densely dotted] (0,-11.95)--(43.5,-11.95);
  \node[left,inner sep=1pt,black!50] at (-1.6,-11.95) {\scriptsize $i=4$};
  \node[right,inner sep=1pt] at (43.9,-11.95) {\scriptsize $\mu_4(\lambda)=(34-\lambda)/3$};
  \draw[black!35,line width=0.3pt,densely dotted] (0,-12.35)--(43.5,-12.35);
  \node[left,inner sep=1pt,black!50] at (-1.6,-12.35) {\scriptsize $i=5$};
  \node[right,inner sep=1pt] at (43.9,-12.35) {\scriptsize $\mu_5(\lambda)=(34-\lambda)/2$};
  \foreach \x/\y in {22/-10.75, 24/-11.55, 27/-11.55, 19/-11.95, 26/-12.35, 29/-12.35} \node[elD] at (\x,\y) {};
  \foreach \x/\y in {42/-10.75, 35/-11.55, 39/-11.95, 41/-12.35} \node[zeD] at (\x,\y) {};
  \foreach \x/\y in {0/-10.75, 3/-10.75, 7/-10.75, 0/-11.15, 1/-11.15, 5/-11.15, 8/-11.15, 0/-11.55, 4/-11.55, 0/-11.95, 9/-11.95, 13/-11.95, 0/-12.35, 2/-12.35} \node[elA] at (\x,\y) {};
  \foreach \x/\y in {12/-11.15} \node[zeA] at (\x,\y) {};
  \draw[densely dotted,line width=0.6pt] (16,-12.59)--(16,-10.53);
  \draw[line width=0.5pt,->] (0,-12.59)--(44.7,-12.59) node[below,inner sep=3pt]{$\lambda$};
  \foreach \t in {0,5,10,15,20,25,30,35,40} \draw[line width=0.5pt] (\t,-12.59)--(\t,-12.67) node[below,inner sep=2pt]{\scriptsize\t};
  \node[inner sep=1pt] at (13,-10.31) {\scriptsize $\lo$};
  \node[inner sep=1pt] at (19,-10.31) {\scriptsize $\hi$};
  \node[inner sep=1pt] at (16,-10.31) {\scriptsize $\ls$};
\end{tikzpicture}
\caption{Rounds 2 to 4 of Algorithm~\ref{algo:main} on the example \eqref{eq:ex}, and the final state, with the same conventions as in Figure~\ref{fig:round1}. Every panel shows the state at the beginning of the round: the points such that $b_{i,j}\leq\lo$ (blue area) are in the sets $A_i$ and the points such that $b_{i,j}\geq\hi$ (gray area) are in the sets $D_i$. The hatched area is the part of the interval $[\lo,\hi]$ that is removed after the test of $\lh$. When a row has no candidate left, it is resolved (dotted line): the expression of $\mu_i(\lambda)$ for $\lambda\in[\lo,\hi]$, shown on the right, is added to $\alpha-\beta\lambda$,
and the row is not visited anymore.
The vertical dotted line is at $\ls=16$.}\label{fig:rounds}
\end{figure}
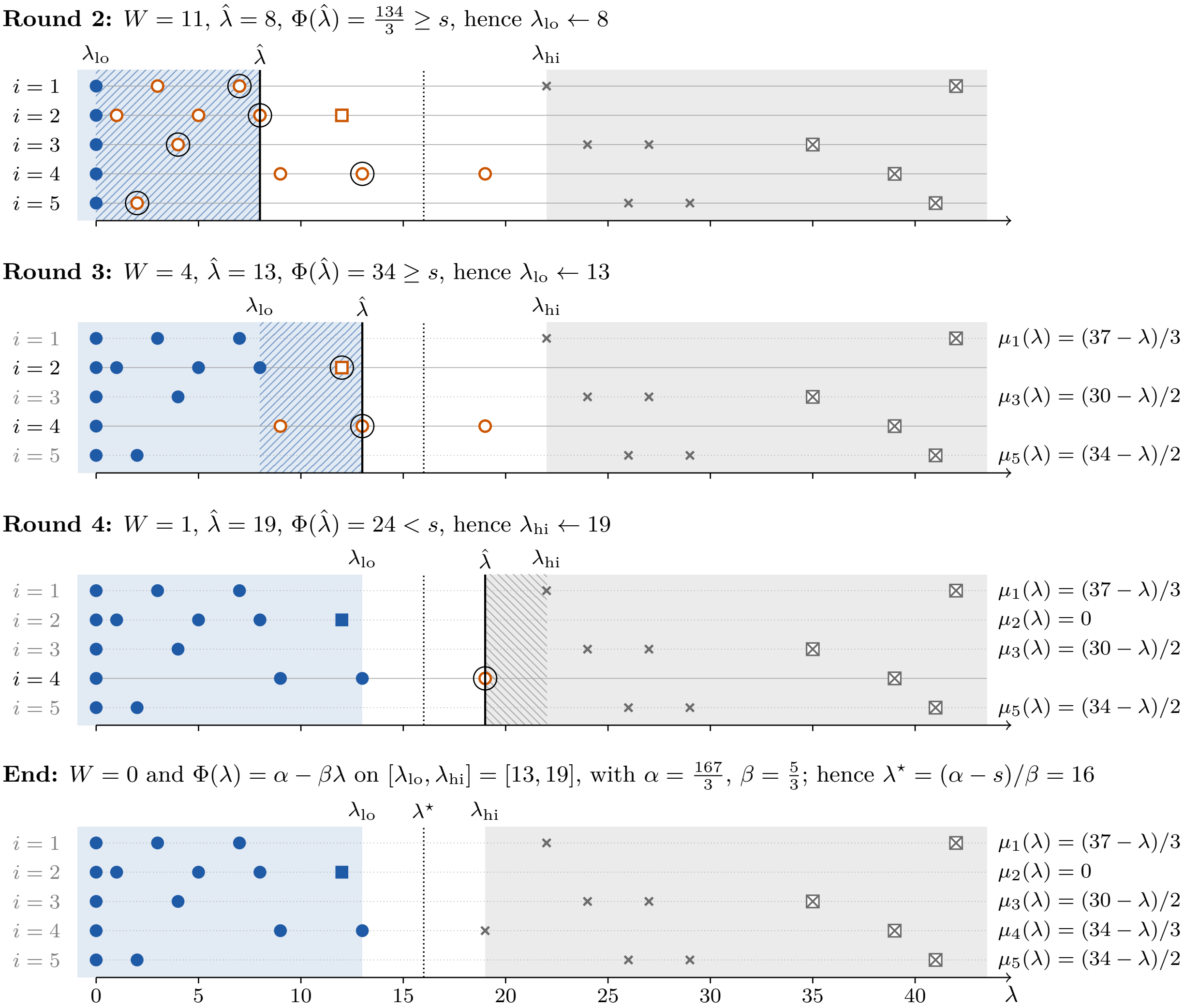

\paragraph{Illustration on the $\lambda$ axis.} For every $i=1,\ldots,n$ and $j\in\J$, let $b_{i,j}:=\varphi_i(y_{i,j})\geq 0$. Since $\varphi_i$ is strictly decreasing on $(-\infty,M_i]$, we have, for every $\lambda\geq 0$, $y_{i,j}\geq\nu_i(\lambda)$ if and only if $b_{i,j}\leq\lambda$. That is, $b_{i,j}$ is the value of $\lambda$ at which the clipping level $\nu_i(\lambda)$ of the row passes through $y_{i,j}$. In particular, $b_{i,j}=0$ if $y_{i,j}=M_i$,
and $b_{i,0}=\|y_i\|_1$ is the smallest value of $\lambda$ for which the row is set to zero.
The positive numbers $b_{i,j}$ are the breakpoints of $\Phi$ mentioned in Remark~\ref{rem:bp}.
It follows from the invariants (I2) and (I4) in Section~\ref{sec:analysis} that, at any time,
$A_i$, $C_i$, and $D_i$ are the sets of indices $j\in\J$ such that $b_{i,j}\leq\lo$, $\lo<b_{i,j}<\hi$, and $b_{i,j}\geq\hi$, respectively. Thus, the algorithm can be viewed as a search
for the position of $\ls$ among the points $b_{i,j}$: the pivot $\lambda_i$ is the point $b_{i,j}$ associated with the median candidate of the row, and the test of $\lh$ in Step~4 settles the status of all the candidates whose point is on one side of $\lh$. The points $b_{i,j}$ are never computed, except for the pivots: comparing $b_{i,j}$ with $\lh$ amounts to comparing $y_{i,j}$ with $\nh_i$.
This is illustrated in Figures~\ref{fig:round1} and~\ref{fig:rounds} for the example \eqref{eq:ex}.

\subsection{Subroutines}

We make precise the two notions of median used by the algorithm.
The \emph{lower median} of a multiset of $N\geq 1$ real numbers is its $\lceil N/2\rceil$-th smallest element.
It can be computed in $\cO(N)$ operations in the worst case \cite{blu73}. If $p$ is the lower median, at least $N/2$ elements are $\leq p$ and at least $N/2$ elements are $\geq p$.

Given real numbers $(\lambda_i)_{i\in\U}$ and positive weights $(w_i)_{i\in\U}$ with sum $W$, a \emph{weighted median} is an element $\lh\in\{\lambda_i : i\in\U\}$ such that
\begin{equation}
\sum_{i\in\U\,:\,\lambda_i<\lh}w_i\leq\frac{W}{2}\quad\mbox{and}\quad\sum_{i\in\U\,:\,\lambda_i>\lh}w_i\leq\frac{W}{2}.\label{eq:wmed}
\end{equation}
It always exists and can be computed in $\cO(|\U|)$ operations in the worst case, by a variant of the linear-time selection algorithm \cite[Chapter 9]{cor09}. An equivalent form of \eqref{eq:wmed} is
\begin{equation}
\sum_{i\in\U\,:\,\lambda_i\leq\lh}w_i\geq\frac{W}{2}\quad\mbox{and}\quad\sum_{i\in\U\,:\,\lambda_i\geq\lh}w_i\geq\frac{W}{2}.\label{eq:wmed2}
\end{equation}

The third subroutine, used in Step~3, is the classical breakpoint search \cite{bru84,mac89,kiw08}:

\begin{lemma}\label{lem:root}
Let $c_1,\ldots,c_N$ be real numbers, with $N\geq 0$, let $k\geq 1$ be an integer, and let $\sigma$ and $\lambda$ be real numbers. The function $\psi:\nu\mapsto\sigma-k\nu+\sum_{l=1}^N(c_l-\nu)_+$ is continuous and strictly decreasing from $+\infty$ to $-\infty$, and the unique root of the equation $\psi(\nu)=\lambda$ can be computed in $\cO(N+1)$ operations.
\end{lemma}
\begin{proof}
The first statement is clear. Let $\bar{\nu}$ be the root. We maintain a set $E\subseteq\{1,\ldots,N\}$, initialized with $\{1,\ldots,N\}$, and numbers $k'$ and $\sigma'$, initialized with $k$ and $\sigma$, such that $\bar{\nu}$ is the root of $\nu\mapsto\sigma'-k'\nu+\sum_{l\in E}(c_l-\nu)_+-\lambda$. While $E\neq\emptyset$, let $v$ be the lower median of $(c_l)_{l\in E}$ and let $\rho:=\sigma'-k'v+\sum_{l\in E}(c_l-v)_+$. If $\rho>\lambda$, then $\bar{\nu}>v$ and the indices $l\in E$ with $c_l\leq v$ are removed from $E$, since the corresponding terms vanish at $\bar{\nu}$. Otherwise, $\bar{\nu}\leq v$ and the indices $l\in E$ with $c_l\geq v$ are removed from $E$, while $k'$ is increased by their number and $\sigma'$ by the sum of the corresponding $c_l$, since $(c_l-\bar\nu)_+=c_l-\bar\nu$ for these indices.
In both cases, the size of $E$ is at least halved, at a cost proportional to this size.
When $E=\emptyset$, $\bar{\nu}=(\sigma'-\lambda)/k'$. The total cost is $\cO(N+N/2+N/4+\cdots+1)=\cO(N+1)$.
\end{proof}

\subsection{The algorithm}

The proposed method is Algorithm~\ref{algo:main}. It is written for a matrix $Y$ satisfying \eqref{eq:assum}; the general case follows from the reduction in Section~\ref{sec:intro}.

\begin{algorithm}[!p]
\caption{Projection onto the $\ell_{1,\infty}$ ball of radius $s$}\label{algo:main}
\begin{algorithmic}[1]
\Require $Y\in\R^{n\times m}$ with nonnegative elements, $s>0$ such that $\norm{Y}>s$
\Ensure $X=P_{\B_s}(Y)$
\Statex \textbf{Initialization}
\State $\lo\gets 0$, $\hi\gets+\infty$, $\alpha\gets 0$, $\beta\gets 0$
\For{$i=1,\ldots,n$}
  \State $y_{i,0}\gets 0$, $M_i\gets\max_{j\in\J}y_{i,j}$
  \State $A_i\gets\{j\in\J : y_{i,j}=M_i\}$, $C_i\gets\J\setminus A_i$, $D_i\gets\emptyset$
  \State $k_i\gets|A_i|$, $\sigma_i\gets k_iM_i$
\EndFor
\State $\U\gets\{i : C_i\neq\emptyset\}$
\Statex \textbf{Main loop}
\While{$\U\neq\emptyset$}
  \For{$i\in\U$}\Comment{Step 1: row pivots}
    \State $p_i\gets$ lower median of $(y_{i,j})_{j\in C_i}$
    \State $\lambda_i\gets\sigma_i-k_ip_i+\sum_{j\in C_i}(y_{i,j}-p_i)_+$
  \EndFor
  \State $\lh\gets$ weighted median of $(\lambda_i)_{i\in\U}$ with weights $(|C_i|)_{i\in\U}$\Comment{Step 2: global pivot}
  \For{$i\in\U$}\Comment{Step 3: evaluation}
    \State $\nh_i\gets$ root of $\sigma_i-k_i\nu+\sum_{j\in C_i}(y_{i,j}-\nu)_+=\lh$\Comment{Lemma~\ref{lem:root}}
  \EndFor
  \State $\hat{\Phi}\gets\alpha-\beta\lh+\sum_{i\in\U}(\nh_i)_+$
  \If{$\hat{\Phi}\geq s$}\Comment{Step 4: pruning; here $\ls\geq\lh$}
    \State $\lo\gets\lh$
    \For{$i\in\U$}
      \State $T_i\gets\{j\in C_i : y_{i,j}\geq\nh_i\}$
      \State $A_i\gets A_i\cup T_i$, $C_i\gets C_i\setminus T_i$, $k_i\gets k_i+|T_i|$, $\sigma_i\gets\sigma_i+\sum_{j\in T_i}y_{i,j}$
    \EndFor
  \Else\Comment{here $\ls<\lh$}
    \State $\hi\gets\lh$
    \For{$i\in\U$}
      \State $T_i\gets\{j\in C_i : y_{i,j}\leq\nh_i\}$
      \State $D_i\gets D_i\cup T_i$, $C_i\gets C_i\setminus T_i$
    \EndFor
  \EndIf
  \For{$i\in\U$ such that $C_i=\emptyset$}\Comment{Step 5: aggregation}
    \State $\U\gets\U\setminus\{i\}$
    \If{$0\in D_i$}
      \State $\alpha\gets\alpha+\sigma_i/k_i$, $\beta\gets\beta+1/k_i$
    \EndIf
  \EndFor
\EndWhile
\Statex \textbf{Output}
\State $\ls\gets(\alpha-s)/\beta$
\For{$i=1,\ldots,n$}
  \State $\mu_i\gets\big((\sigma_i-\ls)/k_i\big)_+$
  \State $x_{i,j}\gets\min(y_{i,j},\mu_i)$, for every $j=1,\ldots,m$
\EndFor
\end{algorithmic}
\end{algorithm}

A few comments are in order. The sets $A_i$ and $D_i$ are written in Algorithm~\ref{algo:main} for clarity, but they need not be stored:
only $k_i$, $\sigma_i$, the candidates, and one flag per row indicating whether the index $0$ belongs to $C_i$, $A_i$, or $D_i$ are needed.
The candidates of every row can be stored contiguously in a working array, initialized with a copy of $Y$, so that moving elements out of $C_i$ amounts to an in-place partitioning.
The interval $[\lo,\hi]$ is not used by the algorithm; it appears only in the analysis.
The initialization corresponds to a first pruning step with $\lh=0$, since $\Phi(0)=\norm{Y}>s$ and $\nu_i(0)=M_i$; it guarantees that $k_i\geq 1$ for every $i$.

\section{Analysis}\label{sec:analysis}

Our main result is the following.

\begin{theorem}\label{th:main}
Let $Y\in\R^{n\times m}$ and $s>0$ be such that \eqref{eq:assum} holds. Then Algorithm~\ref{algo:main} terminates after at most $\lfloor\log_{4/3}(nm)\rfloor+1$ iterations of its main loop, and it returns $X=P_{\B_s}(Y)$. With linear-time subroutines for the lower medians, the weighted medians, and the roots in Step~3, its complexity is $\cO(nm)$ operations in the worst case, and it uses $\cO(nm)$ memory. Consequently, the projection of any matrix $Y\in\R^{n\times m}$ onto $\B_s$ can be computed exactly in $\cO(nm)$ operations.
\end{theorem}

The proof relies on the following invariants,
in which $\psi_i$ is defined by \eqref{eq:psi} with the current values of $k_i$, $\sigma_i$, and $C_i$:
\begin{itemize}
\item[(I1)] $\lo\leq\ls\leq\hi$.
\item[(I2)] For every $i=1,\ldots,n$ and every real $\lambda\in[\lo,\hi]$, we have $y_{i,j}\geq\nu_i(\lambda)$ for every $j\in A_i$, and $y_{i,j}\leq\nu_i(\lambda)$ for every $j\in D_i$.
\item[(I3)] For every $i=1,\ldots,n$, $k_i=|A_i|\geq 1$ and $\sigma_i=\sum_{j\in A_i}y_{i,j}$; moreover, $y_{i,j}\geq y_{i,j'}$ for every $j\in A_i$ and $j'\in C_i$, and $y_{i,j'}\geq y_{i,j''}$ for every $j'\in C_i$ and $j''\in D_i$.
\item[(I4)] For every $i\in\U$ and $j\in C_i$, $\lo<\varphi_i(y_{i,j})<\hi$.
\item[(I5)] $\alpha=\sum_{i\notin\U,\,0\in D_i}\sigma_i/k_i$ and $\beta=\sum_{i\notin\U,\,0\in D_i}1/k_i$.
\end{itemize}

\begin{lemma}\label{lem:cons}
Suppose that (I2) and (I3) hold. Let $i\in\{1,\ldots,n\}$ and let $\lambda$ be a real number in $[\lo,\hi]$. Then:
\begin{itemize}
\item[(a)] $\nu_i(\lambda)$ is the unique root of the equation $\psi_i(\nu)=\lambda$.
\item[(b)] For every $j\in C_i$, $\psi_i(y_{i,j})=\varphi_i(y_{i,j})$.
\item[(c)] If $C_i=\emptyset$, then $\nu_i(\lambda)=(\sigma_i-\lambda)/k_i$. Moreover, $\mu_i(\lambda)=0$ if $0\in A_i$, and $\mu_i(\lambda)=(\sigma_i-\lambda)/k_i$ if $0\in D_i$.
\end{itemize}
\end{lemma}
\begin{proof}
(a) Let $\nu:=\nu_i(\lambda)$. By (I2), $(y_{i,j}-\nu)_+=y_{i,j}-\nu$ for every $j\in A_i$ and $(y_{i,j}-\nu)_+=0$ for every $j\in D_i$. Hence, using (I3) and \eqref{eq:inv}, $\psi_i(\nu)=\varphi_i(\nu)=\lambda$. Since $k_i\geq 1$, $\psi_i$ is strictly decreasing, so that the root is unique.
(b) The same computation applies with $\nu:=y_{i,j}$, using the ordering in (I3) instead of (I2).
(c) The first statement follows from (a), since $\psi_i(\nu)=\sigma_i-k_i\nu$ when $C_i=\emptyset$. By (I2) applied to the index $0$, $\nu_i(\lambda)\leq 0$ if $0\in A_i$ and $\nu_i(\lambda)\geq 0$ if $0\in D_i$, and $\mu_i(\lambda)=(\nu_i(\lambda))_+$.
\end{proof}

\begin{lemma}\label{lem:inv}
The invariants (I1)--(I5) hold after the initialization of Algorithm~\ref{algo:main} and after every iteration of its main loop. Moreover, at every iteration, $\nh_i=\nu_i(\lh)$ for every $i\in\U$, and $\hat{\Phi}=\Phi(\lh)$.
\end{lemma}
\begin{proof}
\emph{Initialization.} (I1) holds because $\ls>0$. (I2) holds because $\nu_i(\lambda)\leq M_i$. (I3) and (I5) are clear. If $j\in C_i$, then $y_{i,j}<M_i$, so that $\varphi_i(y_{i,j})>0$; this is (I4).

\emph{Main loop.} Suppose that (I1)--(I5) hold at the beginning of an iteration. For every $i\in\U$, $p_i=y_{i,j}$ for some $j\in C_i$, so that $\lambda_i=\psi_i(p_i)=\varphi_i(p_i)$ by Lemma~\ref{lem:cons}(b), and $\lo<\lambda_i<\hi$ by (I4). Since $\lh$ is one of the $\lambda_i$, $\lh\in(\lo,\hi)$. Then Lemma~\ref{lem:cons}(a) yields $\nh_i=\nu_i(\lh)$ for every $i\in\U$, and Lemma~\ref{lem:cons}(c) with (I5) yields $\sum_{i\notin\U}\mu_i(\lh)=\alpha-\beta\lh$. Hence, $\hat{\Phi}=\Phi(\lh)$.

Suppose that $\hat{\Phi}\geq s$. By Lemma~\ref{lem:Phi}, $\ls\geq\lh$, so that (I1) holds with the new value $\lo=\lh$. Let $i\in\U$. For every real $\lambda\in[\lh,\hi]$ and $j\in T_i$, $\nu_i(\lambda)\leq\nu_i(\lh)=\nh_i\leq y_{i,j}$; since the interval has shrunk, (I2) is preserved. The elements moved to $A_i$ are larger than the remaining candidates,
and $k_i$ and $\sigma_i$ are updated accordingly, so that (I3) is preserved.
If $j$ remains in $C_i$, then $y_{i,j}<\nh_i\leq M_i$ and, since $\varphi_i$ is strictly decreasing on $(-\infty,M_i]$, $\varphi_i(y_{i,j})>\varphi_i(\nh_i)=\lh$; this is (I4), because $\hi$ is unchanged. The case $\hat{\Phi}<s$ is symmetric: by Lemma~\ref{lem:Phi}, $\ls<\lh$, which gives (I1) with $\hi=\lh$; for every $\lambda\in[\lo,\lh]$ and $j\in T_i$, $\nu_i(\lambda)\geq\nh_i\geq y_{i,j}$, which gives (I2); the elements moved to $D_i$ are smaller than the remaining candidates, which gives (I3); and if $j$ remains in $C_i$, then $\nh_i<y_{i,j}\leq M_i$ and $\varphi_i(y_{i,j})<\lh$, which gives (I4). Finally, in Step~5, a row with $0\in D_i$ that leaves $\U$ is added to $(\alpha,\beta)$,
and the values $k_i$ and $\sigma_i$ of the resolved rows do not change afterward, so that (I5) is preserved.
\end{proof}

\begin{lemma}\label{lem:progress}
Let $W$ and $W'$ be the total numbers of candidates before and after an iteration of the main loop of Algorithm~\ref{algo:main}, respectively. Then $W'\leq\frac{3}{4}W$.
\end{lemma}
\begin{proof}
We use the notation and the results of the proof of Lemma~\ref{lem:inv}.
For every $i\in\U$, we have $p_i\leq M_i$ and $\lambda_i=\varphi_i(p_i)$, so that $\nu_i(\lambda_i)=p_i$ by \eqref{eq:inv}. Suppose that $\hat{\Phi}\geq s$ and let $i\in\U$ be such that $\lambda_i\leq\lh$. Then $p_i=\nu_i(\lambda_i)\geq\nu_i(\lh)=\nh_i$, so that $T_i$ contains all the indices $j\in C_i$ with $y_{i,j}\geq p_i$; since $p_i$ is the lower median, $|T_i|\geq|C_i|/2$. By \eqref{eq:wmed2}, the rows such that $\lambda_i\leq\lh$ contain at least $W/2$ candidates. Hence, at least $W/4$ candidates are removed. Similarly, if $\hat{\Phi}<s$ and $\lambda_i\geq\lh$, then $p_i\leq\nh_i$, so that $T_i$ contains all the indices $j\in C_i$ with $y_{i,j}\leq p_i$ and $|T_i|\geq|C_i|/2$; and the rows such that $\lambda_i\geq\lh$ contain at least $W/2$ candidates.
\end{proof}

\begin{proof}[Proof of Theorem~\ref{th:main}]
\emph{Termination.} Let $W_t$ be the total number of candidates after $t\geq 0$ iterations of the main loop. Since $|A_i|\geq 1$ after the initialization, $W_0\leq nm$. By Lemma~\ref{lem:progress}, $W_t\leq(3/4)^tnm$. Since $W_t$ is an integer and the $(t+1)$-th iteration is executed only if $W_t\geq 1$, the number of iterations is at most $\lfloor\log_{4/3}(nm)\rfloor+1$.

\emph{Correctness.} When the main loop terminates, $\U=\emptyset$ and, by Lemma~\ref{lem:inv}, the invariants hold. By Lemma~\ref{lem:cons}(c) and (I5), $\Phi(\lambda)=\alpha-\beta\lambda$ for every real $\lambda\in[\lo,\hi]$. By (I1), this holds for $\lambda=\ls$, so that $\alpha-\beta\ls=s>0$. Since $\beta=0$ would imply $\alpha=0$, we have $\beta>0$ and $\ls=(\alpha-s)/\beta$. By Lemma~\ref{lem:cons}(c), for every $i$, $\nu_i(\ls)=(\sigma_i-\ls)/k_i$, and thus $\mu_i(\ls)=\big((\sigma_i-\ls)/k_i\big)_+$. By Proposition~\ref{prop:charac}, the output is $P_{\B_s}(Y)$.

\emph{Complexity.} The initialization and the output step cost $\cO(nm)$ operations. Consider an iteration of the main loop with $W$ candidates; note that $|\U|\leq W$. Step~1 costs $\cO(|C_i|)$ for every $i\in\U$, hence $\cO(W)$. Step~2 costs $\cO(|\U|)$. Step~3 costs $\cO(|C_i|)$ for every $i\in\U$ by Lemma~\ref{lem:root}, hence $\cO(W)$. Steps~4 and 5 cost $\cO(W)$. Therefore, there is a constant $c>0$ such that the cost of the main loop is at most $c\sum_{t\geq 0}W_t\leq c\,nm\sum_{t\geq 0}(3/4)^t=4c\,nm$. The memory consists of the working copy of $Y$ and of $\cO(1)$ numbers per row. The last statement of the theorem follows from the reduction in Section~\ref{sec:intro}.
\end{proof}

\section{Discussion and extensions}\label{sec:disc}

We note that any algorithm has to read the $nm$ elements of $Y$ and write the $nm$ elements of the solution. Therefore, the complexity $\cO(nm)$ cannot be improved, and the proposed algorithm is optimal.

\begin{remark}[Numerical robustness]\label{rem:robust}
Algorithm~\ref{algo:main} contains no stopping criterion and no tolerance: it terminates when no candidate is left. In floating-point arithmetic, because of rounding errors, it may happen that $\nh_i$ is slightly larger than $p_i$ in a row where $\nh_i\leq p_i$ in exact arithmetic,
so that the decrease in $W$ guaranteed by Lemma~\ref{lem:progress} could fail.
A simple safeguard is to replace $\nh_i$ by $\min(\nh_i,p_i)$ in the definition of $T_i$ when $\hat{\Phi}\geq s$ and $\lambda_i\leq\lh$, and by $\max(\nh_i,p_i)$ when $\hat{\Phi}<s$ and $\lambda_i\geq\lh$.
This changes nothing in exact arithmetic, and the bound on the number of iterations in Theorem~\ref{th:main} then holds regardless of rounding errors, as long as no overflow occurs,
because the proof of Lemma~\ref{lem:progress} relies only on comparisons.
This safeguard concerns the number of iterations only, not the accuracy of the output: for instance, when $\nu_i(\ls)=0$ for some row, whether the elements of this row in the computed solution
are zero or on the order of the rounding errors depends on these errors.
\end{remark}

\begin{remark}[Practical variants]
The deterministic linear-time selection algorithm \cite{blu73} has a large constant.
In practice, one can use randomized selection, with expected linear complexity. One can even do without medians: Steps~1 and~2 can be replaced by the choice of one candidate, that is, a pair $(i,j)$ with $i\in\U$ and $j\in C_i$, uniformly at random among the $W$ candidates, with $\lh:=\psi_i(y_{i,j})=\varphi_i(y_{i,j})$. Step~4 then removes every candidate $(i',j')$ such that $\varphi_{i'}(y_{i',j'})\leq\lh$, or every candidate such that $\varphi_{i'}(y_{i',j'})\geq\lh$;
if $\lh$ has rank $r$ among the $W$ values $\varphi_{i'}(y_{i',j'})$ of the candidates, at least $\min(r,W-r+1)$ candidates are removed, so that the expected number of candidates removed is at least $W/4$, and the expected complexity of the algorithm is linear.
In Step~3, the equation is the one solved when projecting onto the simplex, except that the number and the sum of the elements above the level are initialized with $k_i$ and $\sigma_i$ instead of zero.
Thus, any algorithm for this projection can be adapted, for instance, the one in \cite{con16};
the worst-case complexity $\cO(nm)$ is preserved only if this algorithm has linear complexity in the worst case.
Note that the pruning in Step~4 uses the exact levels $\nh_i$ and not the pivots $p_i$,
which serve only to choose $\lh$; so, in general, many more than one fourth of the candidates are removed at every iteration.
Also, when the index $0$ is moved to $A_i$, we have $\nh_i\leq 0$, so that all the candidates of the row are moved to $A_i$ in the same iteration: a row that is found to be set to zero is resolved at once.
Finally, Steps~1, 3, and 4 are independent across the rows and can be parallelized.
\end{remark}

\begin{corollary}[Proximity operator of the $\ell_{\infty,1}$ norm]
For every $Y\in\R^{n\times m}$ and $s>0$, the proximity operator of $s\dnorm{\cdot}$ at $Y$, which is $Y-P_{\B_s}(Y)$ by the Moreau identity \cite{bau17}, can be computed exactly in $\cO(nm)$ operations.
Moreover, if $\norm{Y}>s$, then $\ls=\dnorm{Y-P_{\B_s}(Y)}$,
where $\ls$ is as defined in Lemma~\ref{lem:Phi} for the matrix $|Y|$
of the absolute values of the elements of $Y$.
\end{corollary}
\begin{proof}
The first statement follows from Theorem~\ref{th:main}, and the second one from the proof of Proposition~\ref{prop:charac}, in which $\|r_i\|_1\leq\ls$ for every $i$, with equality whenever $\mu_i^\star>0$.
\end{proof}

The proximity operator of the $\ell_{\infty,1}$ norm is the operator studied in \cite{bej22}, with different notation.
We note that the other two operations in this family are easy:
the proximity operator of the $\ell_{1,\infty}$ norm and the projection onto the $\ell_{\infty,1}$ ball are separable with respect to the rows and amount to $n$ projections of vectors of $\R^m$ onto an $\ell_1$ ball.

\begin{remark}[Sum of maxima without absolute values]
Let $c\in\R$ and consider the closed convex set $\Omega_c:=\big\{X\in\R^{n\times m} : \sum_{i=1}^n\max_{j=1,\ldots,m}x_{i,j}\leq c\big\}$. Let $Y\in\R^{n\times m}$, with elements of arbitrary signs, be such that $Y\notin\Omega_c$. The same arguments as in Section~\ref{sec:charac}, without the virtual index $0$ and without the positive part in the definition of $\mu_i$, show that the projection of $Y$ onto $\Omega_c$ has elements $\min\big(y_{i,j},\nu_i(\ls)\big)$, where $\ls>0$ is the unique solution of $\sum_{i=1}^n\nu_i(\ls)=c$. Algorithm~\ref{algo:main} applies with the corresponding simplifications: $\J=\{1,\ldots,m\}$, $\hat{\Phi}=\alpha-\beta\lh+\sum_{i\in\U}\nh_i$, every resolved row is aggregated into $(\alpha,\beta)$, including the rows that are resolved after the initialization, and $\mu_i=(\sigma_i-\ls)/k_i$. The complexity is $\cO(nm)$ as well.
\end{remark}

\section{Numerical experiments}\label{sec:exp}

The purpose of these experiments is to illustrate the complexity results, not to propose the fastest code in practice: the constants depend on the implementation and on the machine.
Therefore, besides the computation times, we report work counts (numbers of elements visited, of comparisons or of iterations, depending on the method),
which do not involve time measurements; they are indicators of the work done, not counts of all the elementary operations.
We display all quantities per element of the matrix, against $nm$ or $m$ on a logarithmic scale. For a method of linear complexity, the curves are bounded; for a method whose cost is of order $nm\log(nm)$ on the inputs considered, they grow linearly with $\log(nm)$.

\paragraph{Implementation and setting.} Our implementation of Algorithm~\ref{algo:main} is written in C. The medians and the weighted medians are computed by a selection routine written for this purpose: quickselect with a median-of-three pivot, in which a step that removes less than one eighth of the current range is followed by a step with the median of the medians of groups of five as pivot \cite{blu73}, so that its complexity is linear in the worst case.
The safeguard of Remark~\ref{rem:robust} is implemented.
The sums $\sigma_i$ and the coefficients $\alpha$ and $\beta$ are accumulated with compensated summation. In the output step, one residual correction is performed on the affine equation $\sum_{i\in I}(\sigma_i-\lambda)/k_i=s$, where $I$ is the set of the rows such that $0\in D_i$ at termination; this reduces the cancellation in the computation of small clipping levels. Rounding errors in the identification of the set $I$ can still affect the norm of the output relative to $s$.
We compare our implementation with the codes published by the authors of the following methods, used without modification:
Quattoni et al.~\cite{qua09}; Chu et al.~\cite{chu20}; B\'ejar et al.~\cite{bej22}, in its two variants, based on sorting and on active sets; and Algorithm~2 of Perez et al.~\cite{per24}, which we refer to as the heap-based algorithm.
The methods of Sra~\cite{sra11,sra12} and Chau et al.~\cite{cha18,cha19} are not included: they stop according to a tolerance, and no public implementation in C is available. The code of Chu et al.\ stops when the norm of its Newton step is less than $10^{-10}$, or after 30 iterations (see the hard inputs below).
All codes are compiled with gcc~11.4 with the option \texttt{-O3} and run on one core of a laptop with an Apple arm64 processor, in a Linux virtual machine.
For every size and every radius, several matrices are generated: five for the random matrices considered below, three when $nm>10^7$, and three for the hard inputs.
For every matrix, the time is that of the call to the method only, taken as the minimum over up to five runs;
conversions between storage conventions are excluded. We report the median over the matrices of the times and of the work counts; in the figures, thin vertical bars show the range from the smallest to the largest value,
and they are hidden by the markers when this range is small. The values given in the text are rounded. The difference between two matrices is the largest absolute difference between their elements.
The work counts are as follows: for Algorithm~\ref{algo:main},
the number of elements visited by the passes of the selection routine and of the root search of Lemma~\ref{lem:root}, plus $\sum_t W_t$ for the other steps (we call this sum the number of elements visited);
for the heap-based algorithm, the number of comparisons made by the heap operations; for Chu et al., the number of Newton iterations, each of which visits every element of the rows still active; for the active-set variant of B\'ejar et al., the number of scans of a row per row, each scan visiting a whole row.
The method of Quattoni et al.\ sorts the rows and then all the elements; the sorting variant of B\'ejar et al.\ sorts the $\ell_1$ norms of the rows and then the rows that its lower bound on $\ls$ does not discard.
The code used to run the experiments is available on the author's webpage.

\paragraph{Exactness and bounds of Theorem~\ref{th:main}.} On 3560 small matrices with integer elements,
including ties, zero rows, and radii close to $0$ or to $\norm{Y}$,
the output of our implementation coincides with the solution computed in exact rational arithmetic up to $3\cdot 10^{-16}\max_{i,j}|y_{i,j}|$.
Its zero pattern is the exact one in all cases but 15; these are among
the 796 matrices for which the radius was chosen so that $\ls$ is a breakpoint of $\Phi$. In each of them, $\|y_i\|_1=\ls$ for some row, so that $\nu_i(\ls)=0$ and the zero pattern of the solution is not stable with respect to perturbations at the level of the rounding errors (in these cases, the radius itself is not a floating-point number);
the elements of this row in the output are on the order of the rounding errors instead of zero.
On 56 larger random matrices, up to $1500\times1500$, with six radii each, from $10^{-4}\norm{Y}$ to $0.999\norm{Y}$, the output coincides with a sort-based reference up to $7.2\cdot10^{-15}\max_{i,j}|y_{i,j}|$ (546 runs, the matrices with $nm\leq10^5$ being processed with two variants of the selection routine). In these two tests, the number of candidates decreases by at least one fourth at every round. On the larger matrices, the number of rounds is at most about $49\%$ of the bound $\lfloor\log_{4/3}(nm)\rfloor+1$, and $\sum_t W_t\leq 2.32\,nm$, to be compared with the bound $4nm$ of the proof; on the small ones, the bound on the number of rounds is attained (when $n=m=1$, with one round) and $\sum_t W_t\leq 2.75\,nm$. In a separate test, on a Gaussian matrix of size $100\times80$
scaled by $10^{-150}$, $1$, and $10^{150}$,
with radii from $10^{-15}\norm{Y}$ to $(1-10^{-15})\norm{Y}$, the output satisfies the optimality conditions used in the proof of Proposition~\ref{prop:charac} up to a relative residual of $2\cdot10^{-14}$.

\paragraph{Random matrices.} We take $Y$ with independent elements uniformly distributed on $[0,1]$ and $s=c\norm{Y}$, with $c\in\{0.001,0.1,0.5,0.9\}$.
For such matrices, a fraction of about $\mu_i(\ls)$ of the elements of the $i$-th row is left unchanged, and the mean of the clipping levels is $s/n=c\,\norm{Y}/n$, which is close to $c$. Accordingly, the fraction of the elements left unchanged by the projection in the rows that are not set to zero, which is roughly $J/(nm)$ in the notation of \cite{per24},
was within $0.018$ of $c$ in all our runs, regardless of the size.
The levels themselves can be far from $c$: when $c=0.001$, up to $95\%$ of the rows are set to zero.
We consider square matrices, matrices with $m=100$, and matrices with $n=100$, with $nm$ from $10^4$ to $10^8$; for $nm=10^8$, only our method, the heap-based algorithm, and the method of Chu et al.\ are run, for memory reasons.

\begin{figure}[!tbp]
\centering
\includegraphics[width=\textwidth]{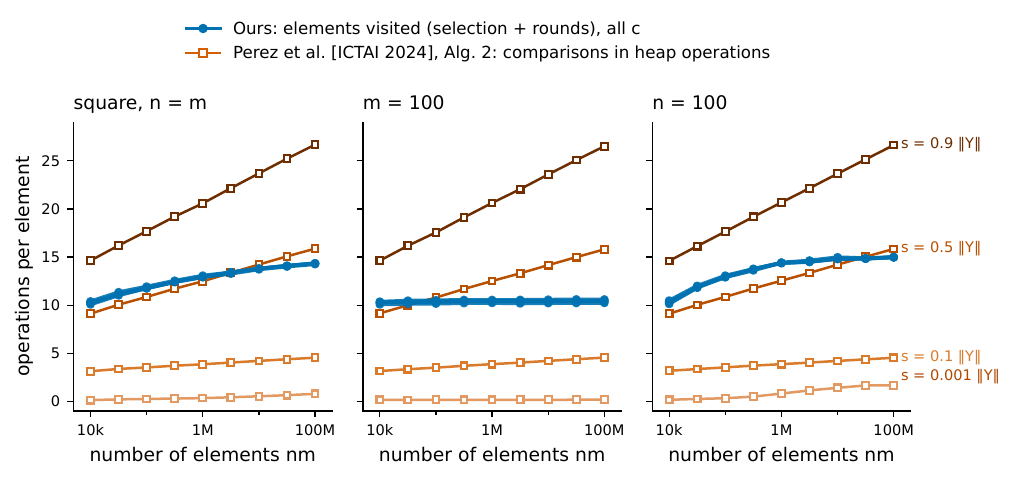}
\caption{Operation counts per element on random matrices with elements uniform on $[0,1]$, for $s=c\norm{Y}$; for these matrices, $J/(nm)\approx c$.
Algorithm~\ref{algo:main}: number of elements visited, as defined in the text, divided by $nm$ (one curve for every value of $c$; they nearly coincide).
Heap-based algorithm of \cite{per24}: comparisons made by the heap operations, divided by $nm$. Markers: median over the matrices; vertical bars: range from the smallest to the largest value.}\label{fig:counts}
\end{figure}

Figure~\ref{fig:counts} shows the operation counts of Algorithm~\ref{algo:main} and of the heap-based algorithm.
The number of elements visited by Algorithm~\ref{algo:main} stays between 10 and 15 per element, regardless of the radius;
it increases slightly with $m$ for small sizes and then levels off.
For $c\in\{0.1,0.5,0.9\}$, the number of comparisons of the heap-based algorithm grows approximately linearly with $\log_{10}(nm)$, with a slope close to $c\log_2(10)$ per decade, which is consistent with the term $J\log(nm)$ of the complexity bound of \cite{per24}. For $c=0.001$, the slope depends strongly on the shape of the matrix.

\begin{figure}[!tbp]
\centering
\includegraphics[width=\textwidth]{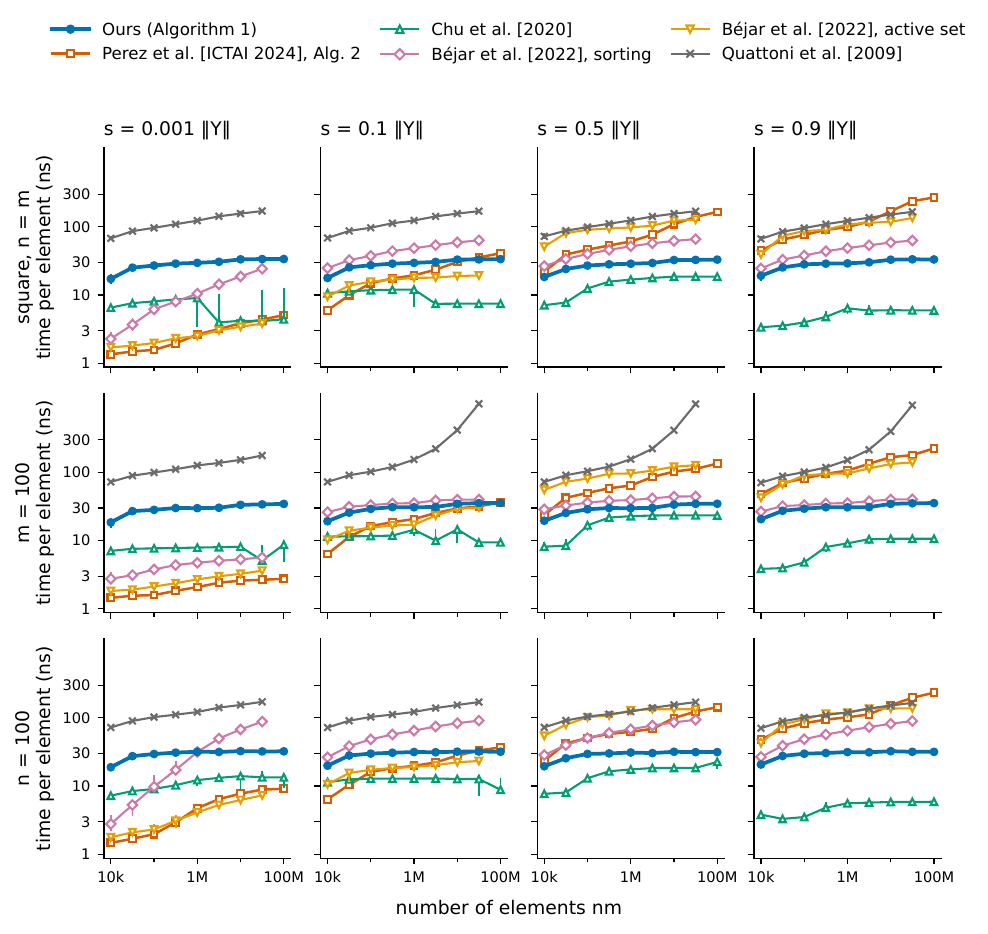}
\caption{Computation time per element on random matrices with elements uniform on $[0,1]$, for $s=c\norm{Y}$ with $c\in\{0.001,0.1,0.5,0.9\}$ (columns),
for square matrices, matrices with $m=100$, and matrices with $n=100$ (rows).
One core; for every matrix, minimum over up to five runs. Markers: median over the matrices; vertical bars: range from the smallest to the largest value.}\label{fig:times}
\end{figure}

The computation times are shown in Figure~\ref{fig:times}. For $nm\geq 3\cdot10^4$,
the time of Algorithm~\ref{algo:main} lies between 24 and 36\,ns per element, for every shape and every radius;
since its work count per element levels off (Figure~\ref{fig:counts}), we attribute its slow increase with $nm$ to the memory hierarchy; we did not test this explanation.
The time of the heap-based algorithm grows with $nm$, all the more so when $c$ is large;
for square matrices, it goes from 45 to 269\,ns per element when $c=0.9$, so that it is 8 times slower than Algorithm~\ref{algo:main} for $nm=10^8$.
It is faster than Algorithm~\ref{algo:main}
when $c=0.001$, that is, when the radius is very small, and when $c=0.1$ up to $nm\approx10^7$.
The method of Chu et al.\ is the fastest in most cases, with 3 to 24\,ns per element, nearly constant for $nm\geq10^6$ when $c\geq 0.1$;
when $c=0.001$, its time depends on the matrix, by a factor of up to 3, and
the heap-based algorithm and the active-set variant of B\'ejar et al.\ are faster for most sizes.
The time of the sorting variant of B\'ejar et al.\ grows with $\log m$,
and that of the method of Quattoni et al.\ with $\log(nm)$,
from about 70 to 170\,ns per element, and up to 1000\,ns for $m=100$ and large $n$.
All outputs coincide with ours up to $6\cdot10^{-9}$, the elements of $Y$ being in $[0,1]$.

\paragraph{Hard inputs.} Random matrices do not show the worst case of every method. We now consider, for every method, inputs on which its cost per element grows with the size.
The method of Quattoni et al.\ sorts all the elements, and the sorting variant of B\'ejar et al.\ sorts every row that is not discarded by its lower bound on $\ls$; so, their cost per element already grows with the size on generic inputs, such as the random matrices above with $c\geq 0.1$, and no specific construction is needed.
For the heap-based algorithm, the hard regime is $J\approx nm$: we take $Y$ uniform as above with $s=0.99\norm{Y}$.

The method of B\'ejar et al.\ generates an increasing sequence $(\lambda_t)_t$ by Newton steps on the equation $\Phi(\lambda)=s$ from the left of $\ls$: $\lambda_{t+1}$ is the root of the affine function that coincides with $\Phi-s$ on the piece of $\Phi$ containing $\lambda_t$.
Since $\Phi$ is convex and piecewise affine, every step crosses at least one breakpoint, and in general many, except the last one, which starts in the piece of $\Phi$ containing $\ls$ and reaches it.
We construct matrices in which every row contains groups $0,\ldots,G-1$ of $n_g\approx q^g$ equal elements $\tau+d_g$,
where $q>1$, $\tau>0$, and $d_0>d_1>\cdots>0$,
the other elements being in $(0,\tau/2)$, and we set $s=n\tau$, so that the clipping level of every row is $\tau$. With $K_g:=n_0+\cdots+n_g$,
a Newton step started in the piece of $\Phi$ in which exactly the groups $0,\ldots,g$ are above the level ends at $\lambda=\sum_{h\leq g}n_hd_h$. If exactly the groups $0,\ldots,g+1$ are above the level at this point, this level is $\tau+n_{g+1}d_{g+1}/K_{g+1}$;
so, for $g\leq G-3$, this is the case if $d_{g+2}<(n_{g+1}/K_{g+1})\,d_{g+1}$.
We take $q=1.7$, $\tau=d_0=1$, and $d_{g+1}=0.9\,(n_{g+1}/K_{g+1})\,d_g$,
and we checked that this condition holds for every $g$ in the matrices considered. For these matrices, the implementation of \cite{bej22} starts at $\lambda=d_0=n_0d_0$, the end of the step from the first piece;
it then makes $G-2$ steps, each of which crosses the breakpoints of one group, one step that stays in the last piece and reaches $\ls=\sum_{h\leq G-1}n_hd_h$, and one more iteration, in which convergence is detected.
Thus, the number of iterations is $G$, which grows like $\log_{1.7}m$.
The rows are identical, up to a random permutation of their elements.

The method of Chu et al.\ is a semismooth Newton method for the system of optimality conditions, whose unknowns are $\lambda$ and the clipping levels $\mu_i$.
At every iteration, the level $\mu_i$ of every row still active is updated by one Newton step on the equation $\sum_{j=1}^m(y_{i,j}-\mu)_+=\lambda$, and $\lambda$ is updated so that these levels sum to $s$; a row is discarded when $\lambda$ exceeds its $\ell_1$ norm,
and its level is not updated anymore.
Every level updated in this way remains at most the solution of this equation for the current value of $\lambda$ \cite[Corollary~1]{chu20}, but it can be on either side of its final value.
On the matrices above, it converges in three iterations, because identical rows are determined by this constraint.
Therefore, we construct matrices with two kinds of rows.
In half of the rows, there is one element equal to $20$, the others being in $(0,6)$; their clipping level is $15$ and their role is to absorb the coupling.
In the other half, there is one element equal to $11$,
eight elements equal to $10.5$, and groups $0,\ldots,G-1$ of $n_g\approx 10\,r^g$ equal elements $10-e_g$ with $0<e_0<\cdots<e_{G-1}<2$, the other elements being in $(0,6)$;
their clipping level is $10$. Here, $n$ is even and $s=25n/2$, so that $\ls=5$.
The first iteration brings the levels of the two kinds of rows to $17$ and $8$, so that, in the rows of the second kind, all the groups are above the level. Then, when the levels are $15+\delta$ and $10-\delta$ and exactly the groups $0,\ldots,p$ are above the level $10-\delta$, the next iteration yields $\delta=E_p/(10+K_p)$, with $K_p:=\sum_{h\leq p}n_h$ and $E_p:=\sum_{h\leq p}n_he_h$. This value is less than $e_p$,
and the distances $e_g$ are chosen so that it is larger than $e_{p-1}$ (with $e_{-1}:=0$), with a margin;
thus, every iteration makes exactly one group leave the set of elements above the level. We take $r=1.5$;
then the number of iterations is $G+3\approx\log_{1.5}(m/40)+3$:
the first one, $G$ iterations in which one group leaves, one that reaches the solution, and one in which convergence is detected.

\begin{figure}[!tbp]
\centering
\includegraphics[width=\textwidth]{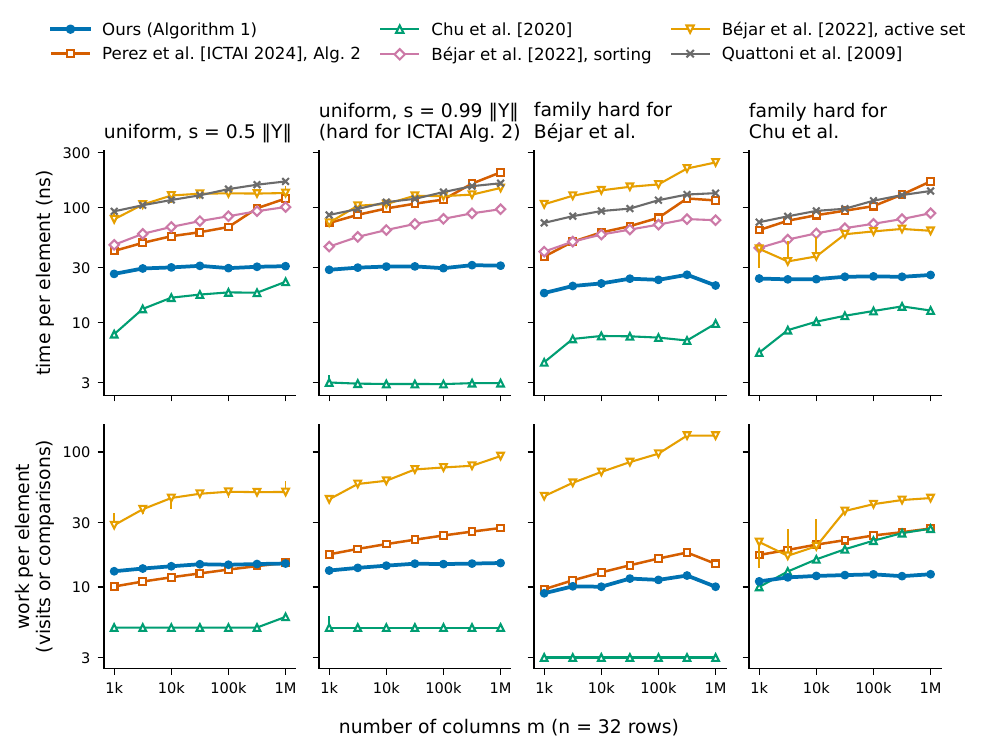}
\caption{Hard inputs, for $n=32$ rows and $m$ from $10^3$ to $10^6$ columns. Columns, from left to right: uniform elements with $s=0.5\norm{Y}$ (reference) and with $s=0.99\norm{Y}$ (hard for the heap-based algorithm of \cite{per24});
matrices constructed to be hard for the method of B\'ejar et al.~\cite{bej22} and for that of Chu et al.~\cite{chu20}.
Top: time per element. Bottom: work per element; for Algorithm~\ref{algo:main}, elements visited; for \cite{per24}, comparisons; for \cite{chu20}, Newton iterations; for the active-set variant of \cite{bej22}, scans of a row per row.
The two sorting-based methods are not shown in the bottom row. Markers: median over three matrices; vertical bars: range from the smallest to the largest value.}\label{fig:hard}
\end{figure}

Figure~\ref{fig:hard} shows the results, for $n=32$ and $m$ from $10^3$ to $10^6$.
On its hard inputs, the work per element of every method grows with the size:
from 17 to 27 comparisons per element for the heap-based algorithm (from 73 to 203\,ns);
for the method of B\'ejar et al., from 11 to 24 Newton iterations, instead of 6 to 9 on uniform matrices, and from 47 to 132 scans of every row for its active-set variant,
which recomputes its active sets at every iteration (from 107 to 247\,ns);
for the method of Chu et al., from 10 to 27 iterations, instead of 5 or 6, exactly as predicted by the construction. On all these inputs, Algorithm~\ref{algo:main}
visits between 9 and 15 elements per element and takes between 18 and 32\,ns per element.

The separation is clearer in the work counts than in the times. In particular, the method of Chu et al.\ remains faster than ours on its hard inputs
(13 versus 26\,ns per element for $m=10^6$):
its iterations are inexpensive passes over the data, and with our construction their number grows only like $\log m$.
With $n=2$ and $m=10^7$, the construction requires 33 iterations; the implementation of \cite{chu20} stops after at most 30 iterations, and its output then differs from the solution by $3\cdot10^{-10}$.

\paragraph{Accuracy.} On the matrices constructed for the method of Chu et al., for which $\ls=5$ and the clipping levels are $10$ and $15$, the heap-based algorithm and the active-set variant of B\'ejar et al.\
return matrices that differ from the solution by up to $3.4\cdot10^{-7}$ for $m\geq 3\cdot10^5$;
both update sums by adding and removing elements one at a time, so that the rounding errors accumulate.
The output of Algorithm~\ref{algo:main} coincides exactly with the solution, which is known in closed form for these matrices (every element is clipped at the level $10$ or $15$ of its row), for the seven values of $m$ of Figure~\ref{fig:hard};
the sort-based reference used in the tests above differs from it by at most $2\cdot10^{-15}$.

\paragraph{Summary.} The method of Chu et al.\ is the fastest in practice in most of our experiments,
and the heap-based algorithm is the fastest for most sizes when the radius is very small ($c=0.001$).
Among the exact methods compared, Algorithm~\ref{algo:main} is the only one with a proved bound on the work per element
that is independent of the size, the radius, and the data (Theorem~\ref{th:main});
the implementation of \cite{chu20} performs a bounded number of iterations only because it stops after 30 of them, at the price of exactness. This is visible on the inputs that are hard for the other methods, on which their work per element grows like the logarithm of the size, whereas Algorithm~\ref{algo:main} visits between 9 and 15 elements per element.

\section*{Statement on the use of AI}

The conceptual design of the method is due to the author. The AI model Claude Fable (Anthropic) was used extensively to write the code, to run the experiments, and to produce the text and the figures of the paper.

\bibliographystyle{abbrv}
\bibliography{paper}

\end{document}